\AddToHook{package/hyperref/before}{\RequirePackage{amsmath,amssymb}\RequirePackage{algorithm}}
\documentclass[pdflatex,sn-basic]{sn-jnl}

\pdfoutput=1
\usepackage[T1]{fontenc}
\usepackage[utf8]{inputenc}
\usepackage{textcomp}
\usepackage{microtype}
\usepackage{xcolor}
\usepackage{graphicx}
\usepackage{tikz}
\usetikzlibrary{arrows.meta}
\usepackage{xurl}
\hypersetup{
  pdftitle={Quantum Estimation of Normalized Persistent Sheaf Betti Numbers},
  pdfauthor={Minghua Wang and Vasileios Maroulas},
  hidelinks,
  pdfcreator={LaTeX}}
\setcitestyle{authoryear,round,semicolon,aysep={},yysep={,}}
\theoremstyle{thmstyleone}
\newtheorem{theorem}{Theorem}
\newtheorem{proposition}{Proposition}
\newtheorem{lemma}{Lemma}
\newtheorem*{theoremstar}{Theorem}
\theoremstyle{thmstyletwo}

\usepackage{algpseudocode}
\algrenewcommand{\algorithmicrequire}{\textbf{Input:}}
\algrenewcommand{\algorithmicensure}{\textbf{Output:}}
\algnewcommand{\AlgorithmPart}[2]{\Statex
  \parbox[b]{\linewidth}{\vspace{0.25\baselineskip}\sffamily\bfseries
    Part #1: #2\strut\par}}
\usepackage[capitalize]{cleveref}
\usepackage{array}
\usepackage{booktabs}
\newcommand{\JournalFigureWidth}{119mm}

\definecolor{figureaccent}{HTML}{456B82}
\definecolor{figureink}{HTML}{33383D}

\begin{document}

\title{Quantum Estimation of Normalized Persistent Sheaf Betti Numbers}

\author{\fnm{Minghua} \sur{Wang}}
\author{\fnm{Vasileios} \sur{Maroulas}}
\affil{\orgdiv{Department of Mathematics}, \orgname{University of Tennessee},
  \orgaddress{\city{Knoxville},~\state{TN}~\postcode{37996},~\country{USA}}}

\abstract{A persistent sheaf Betti number counts independent cohomology
classes that extend from a subcomplex to the ambient simplicial complex.
We give a quantum algorithm for estimating this count as a fraction
of the cochain dimension of the subcomplex in the same degree.
The algorithm queries simplex membership, stalk dimensions, and
entries of facet restriction maps in superposition. We use quantum
singular value transformation to implement two nested polynomial
filters. The first approximates an orthogonal projection that isolates
the obstruction to extending a cocycle. The second approximates the projector
onto the kernel of the persistent sheaf Laplacian, which contains one
harmonic representative of each extendable class.
On the maximally mixed state over valid cochain coordinates, the ideal
acceptance probability equals the normalized count even when stalk
dimensions vary or vanish.
The input supplies polynomial upper bounds on stalk dimensions and
the norms of restriction maps, along with inverse-polynomial lower
bounds on the fraction of valid coordinates and two spectral gaps.
Both sampling and coherent amplitude estimation then achieve inverse-polynomial
additive error at fixed confidence using polynomially many queries,
including those for state preparation. The qubit count grows at most
linearly with the number of vertices, excluding oracle workspace.
We tested a specialized seven-qubit implementation on IonQ Forte
Enterprise~1 for two sheaves on the same filled triangle. The sheaves
differ in just one restriction map. Rescaling and rounding the measured
acceptance frequencies recovered the predicted persistent sheaf Betti
numbers of two and one.}


\maketitle

\section{Introduction}\label{sec_introduction}

Persistent homology describes how topological features of data survive as a
scale parameter changes. Its numerical summaries, persistent Betti numbers,
count independent homology classes that persist between two levels of a
filtration~\citep{edelsbrunner2002persistence,zomorodian2005computing}.
Computing these quantities becomes challenging when the
underlying simplicial complexes contain many high-dimensional simplices:
on \(n\) vertices, the number of simplices in a degree that grows with \(n\)
can be exponential in \(n\). This growth has motivated quantum algorithms
that estimate topological invariants through implicitly represented
operators~\citep{lloyd2016,hayakawa2022,ameneyro2024,berry2024,mcardle2026}.

For a fixed filtration, these invariants depend on the underlying
complexes. Data attached to individual simplices, and rules for comparing
those data, can carry additional structure. Cellular sheaves
incorporate this structure by assigning vector spaces to simplices and
compatible linear maps to face relations~\citep{hansen2019}. Their
cohomology depends on both the topology and these maps. Choosing a scalar
space at every simplex and identity maps recovers ordinary persistence;
changing the maps can distinguish inputs with the same underlying
filtration. The persistent sheaf Laplacian~\citep{wei2025}
has kernel isomorphic to the persistent sheaf cohomology space.
We use this characterization to give a quantum estimation algorithm
with explicit local access assumptions and resource guarantees.

We develop a quantum algorithm for estimating normalized persistent
sheaf Betti numbers. For an inclusion of simplicial complexes
\(\iota:X\hookrightarrow Y\), a cellular sheaf \(\mathcal F\) on \(Y\), and a fixed
cohomological degree \(q\), the persistent sheaf Betti number
\(\beta_q^{X\hookrightarrow Y}\) is the dimension of the
space of degree-\(q\) cohomology classes on \(X\) that extend to \(Y\).
Our target is
\[
  p=\frac{\beta_q^{X\hookrightarrow Y}}{N},
  \qquad N=\dim C^q(X;\mathcal F\vert_X)>0,
\]
where \(\mathcal F\vert_X=\iota^*\mathcal F\) is the pullback of \(\mathcal F\) to
\(X\), and \(C^q(X;\mathcal F\vert_X)\) is the vector space of sheaf-valued
assignments to the \(q\)-simplices of \(X\). The task is to
estimate \(p\) to additive error \(\varepsilon\) using coherent queries for
simplex membership, stalk dimensions, and facet restriction-map entries.

The restriction maps carry information absent from the input models of
existing quantum algorithms for ordinary persistence.
Extending these algorithms to sheaf persistence therefore requires
incorporating the restriction data into their operator constructions.

\subsection{Contributions}\label{sec_contributions}

\begin{enumerate}
\item \textbf{A quantum algorithm for sheaf persistence.}
We estimate \(p\) for general compatible linear restriction maps without
constructing cocycle extensions. For a cochain on \(X\), consider the
coboundary of its zero extension to \(Y\). We project out the component
that can be canceled by assigning values outside \(X\). The residual
vanishes exactly when a cocycle extension exists. Requiring orthogonality
to coboundaries on \(X\) then selects a unique representative of each
extendable class.

We stack the residual map with the codifferential on \(X\) to obtain
a factor \(T\) of the persistent sheaf Laplacian. The circuit uses two
nested filters based on quantum singular value transformation
(QSVT)~\citep{gilyen2019}. Within the encoding of \(T\), the
\emph{constraint filter} uses local restriction-map entries to approximate
the projection defining the residual. The \emph{Laplacian kernel filter}
acts on this encoding to approximate the projector onto \(\ker T\).

\item \textbf{Accuracy and resource bounds.}
Our preparation circuit targets the maximally mixed state over valid
cochain coordinates without prior knowledge of \(N\). In this state,
each \(q\)-simplex of \(X\) has weight proportional to its stalk
dimension. The ideal measurement therefore accepts with probability
\(p\) even when stalk dimensions vary or vanish.
\Cref{thm_main} controls the bias from preparation and both filters
and gives query bounds for independent sampling and coherent amplitude
estimation. These bounds include state preparation and the product
of the two filter costs. Under the density, dimension, norm, and
spectral gap promises of \cref{sec_promises},
both methods achieve inverse-polynomial additive error at fixed
confidence using polynomially many queries and \(O(n)\) qubits,
excluding workspace internal to the supplied oracles.

\item \textbf{A seven-qubit hardware experiment.}
We implemented the kernel measurement on IonQ Forte Enterprise~1 for
two sheaves on the same filled triangle (\cref{sec_triangle_experiment}).
Changing a single restriction map reduces the number of independent
classes that extend in degree one from \(2\) to \(1\). We encoded the
maps directly and used a common pair of filters tailored to the known
singular values. From a single batch of measurements, we recovered
both persistent sheaf Betti numbers by multiplying each acceptance
frequency by \(N=4\) and rounding.
\end{enumerate}

\subsection{Related work}\label{sec_related_work}

The closest results address two parts of the present task: classical
persistence with sheaf coefficients and quantum estimation of ordinary
persistence. Cellular sheaf Laplacians~\citep{hansen2019} and their
persistent extension~\citep{wei2025} supply the cohomological
meaning of the kernel. Related work uses harmonic representatives in
ordinary persistence~\citep{basu2024harmonic} and defines persistent
Laplacians for inclusions of Hilbert cosheaves~\citep[\S4.4.1]{wolf2025generalized}.
The combinatorial persistent Laplacian~\citep{lieutier2014harmonic,wang2020spectral}
admits a Schur-complement characterization~\citep{memoli2022} that extends to
simplicial maps~\citep{gulen2023} and connects these operators to the
classical theory of shorted operators~\citep{anderson1975}.
We use these mathematical constructions to obtain a quantum estimator
from local sheaf oracles.

Classical methods include discrete Morse reduction for cellular sheaf
cohomology~\citep{curry2016morse} and barcode computation for sheaves
varying over a fixed complex~\citep[Thm.~16]{dey2024complexes}.
PETLS computes persistent sheaf Laplacians for one-dimensional real
stalks~\citep[\S3.2]{jones2025petls}. Persistent sheaf Laplacians also have
classical applications to protein analysis~\citep{hayes2025,ren2026}
and image analysis~\citep{wang2026}.

The quantum algorithm~\citep{lloyd2016} used spectral estimation
to approximate normalized ordinary Betti numbers. Subsequent
constructions extended this approach to persistence.
The quantum algorithm~\citep{hayakawa2022} estimates normalized
persistent Betti numbers using simplex-membership oracles. It encodes the
persistent Laplacian through a Schur complement and a pseudoinverse.
The estimate is then obtained by approximating its kernel projector.
A persistent Dirac operator provides another spectral
approach~\citep{ameneyro2024}. For nested clique complexes of unweighted
graphs, quantum walks also estimate normalized persistent Betti numbers
given nearly uniform simplex samples and suitable spectral
gaps~\citep[Thm.~6]{hayakawa2026walks}.
In our setting, simplex membership is
supplemented by stalk dimensions and restriction-map entries, which
determine the persistent count with sheaf coefficients.
Another algorithm for ordinary persistence~\citep{mcardle2026} constructs projectors onto
boundary kernels, images, and their intersections using nested QSVT,
with explicit control of approximation errors. With scalar stalks and
identity restrictions, our target reduces to its normalized persistent
quantity, since \(N=\lvert X_q\rvert\). Our construction implements the sheaf
extension constraint from local restriction-map entries and accounts for
variable and zero stalk dimensions, padding, and preparation of the mixed
cochain input.
The detailed resource comparison in Appendix~\ref{sec_resource_comparison}
states the accuracy, input, and spectral assumptions for our method
and two scalar constructions.

The cohomology approach~\citep{nghiem2025cohomology} estimates
ordinary Betti numbers on a
triangulated manifold described by simplex adjacency and incidence data,
with geometric weights. Related algorithms for structured classical
descriptions of complexes also use a different model of input access
from the local sheaf oracles assumed here~\citep{nghiem2025,nghiem2026hybrid}.
A related quantum algorithm estimates normalized persistent Mayer Betti
numbers~\citep[Thm.~2]{nghiem2026mayer}. Earlier hardware experiments
estimated ordinary Betti numbers~\citep{huang2018demonstration,scali2024density}
and tested Laplacian circuits~\citep{akhalwaya2024noisy}.

Our construction uses established QSVT and projector techniques.
In particular, the inverse-square-root gap dependence follows from standard
singular-value filtering. Complementary Gram operators with endpoint
filters can attain the same exponents under the same encoding and
selected-subspace access assumptions~\citep{gilyen2019}.

Classical algorithms provide benchmarks for quantum estimation of
topological invariants~\citep{akhalwaya2025montecarlo,sorci2025classical}.
The classical estimator for ordinary normalized
Betti numbers~\citep[Thm.~1.1]{apers2023} assumes efficient uniform simplex
sampling and membership tests, a constant-factor estimate of the largest
Laplacian eigenvalue, and a lower bound on the relative spectral gap.
It runs in polynomial time for a constant gap bound and constant
additive error. A classical power method
for persistent Betti numbers is also available~\citep{mcardle2026}.
For sparse contractions, a classical algorithm estimates matrix elements
of even QSVT filters at constant degree and precision~\citep{gharibian2023}.
Analyses of quantum resources and spectral gaps~\citep{berry2024},
including a preprint analysis~\citep{black2023}, further motivate
making the costs of state preparation, spectral resolution, and precision explicit.

The computational task also matters for hardness. Results for low-lying
spectral density estimation~\citep{gyurik2022towards}, for exact
or multiplicative approximation of raw Betti
numbers~\citep{schmidhuber2023}, and for gapped clique homology on
weighted graphs~\citep{king2026} concern different accuracy or decision
requirements. The prepared-state persistence problem~\citep{gyurik2026}
tests the overlap of a supplied state with a
harmonic subspace. Persistence normalized by the initial Betti number
and a variant using low-energy subspaces are studied in a
preprint~\citep{lowe2026}.
These results do not directly establish hardness of
additive estimation of persistent Betti numbers normalized by the
cochain dimension.

The paper proceeds from the invariant to its implementation.
\Cref{sec_preliminaries_and_notation} defines persistent sheaf
cohomology and its spectral characterization.
\Cref{sec_quantum_algorithm} derives the projector measurement,
states the input promises and resource guarantee, and constructs the
circuit. \Cref{sec_triangle_example} shows how changing one restriction
map on a filled triangle prevents a class from extending and tests the
predicted drop in acceptance probability on quantum hardware.
\Cref{sec_discussion} examines the scope of
the estimate and the remaining computational questions.
The appendices contain the implementation details, proofs, and resource comparison.

\section{Preliminaries}\label{sec_preliminaries_and_notation}

\subsection{Cellular sheaves and cohomology}\label{sec_objects}

Let \(Y\) be a finite simplicial complex on \(n\) ordered vertex labels.
If \(\tau\in Y\), then every face \(\sigma\subseteq\tau\) also
belongs to \(Y\). We write \(\sigma\trianglelefteq\tau\) for this
face relation.

A \emph{cellular sheaf} \(\mathcal F\) assigns to each simplex
\(\sigma\in Y\) a finite-dimensional vector space
\(\mathcal F(\sigma)\), called its \emph{stalk}, over a common field
\(\mathbb R\) or \(\mathbb C\). For each face relation it assigns a
linear restriction map
\(\mathcal F_{\sigma\trianglelefteq\tau}:\mathcal F(\sigma)
\to\mathcal F(\tau)\). The restriction map from a simplex to itself is
the identity, and restriction maps compose along chains of faces. In particular,
\(\mathcal F_{\rho\trianglelefteq\tau}
=\mathcal F_{\sigma\trianglelefteq\tau}
\mathcal F_{\rho\trianglelefteq\sigma}\)
for \(\rho\trianglelefteq\sigma\trianglelefteq\tau\).
The stalk dimensions \(\dim\mathcal F(\sigma)\) may vary and may be zero.

Write \(Y_q\) for the set of \(q\)-simplices of \(Y\), each with \(q+1\)
vertices. A degree-\(q\) \emph{cochain} is a family
\(x=(x_\sigma)_{\sigma\in Y_q}\), with one vector
\(x_\sigma\in\mathcal F(\sigma)\) for each \(q\)-simplex.
The cochain space is therefore the direct sum
\(C^q(Y;\mathcal F)=\bigoplus_{\sigma\in Y_q}\mathcal F(\sigma)\).

The \(q\)-dimensional faces of a \((q+1)\)-simplex \(\tau\) are its
\emph{facets}. For each facet \(\sigma\), the restriction map sends
\(x_\sigma\) into the stalk \(\mathcal F(\tau)\). Orient each simplex
by increasing vertex order and write \([\sigma:\tau]\in\{-1,+1\}\)
for the resulting incidence sign. The \emph{coboundary}
\(d^q:C^q(Y;\mathcal F)\to C^{q+1}(Y;\mathcal F)\) is given by
the signed sum~\citep[\S6.2.1]{curry2014sheaves}
\[
(d^q x)_\tau
=\sum_{\sigma\trianglelefteq\tau,\,\dim\sigma=q}
{[\sigma:\tau]}\,\mathcal F_{\sigma\trianglelefteq\tau}(x_\sigma).
\]
Functoriality gives \(d^{q+1}d^q=0\). Thus the
\emph{coboundaries}, the image of \(d^{q-1}\), form a subspace of the
\emph{cocycles}, the kernel of \(d^q\). The sheaf cohomology space is
\begin{equation}\label{eq_sheaf_cohomology}
  H^q(Y;\mathcal F)=\ker d^q/\operatorname{im}d^{q-1},
\end{equation}
which identifies cocycles that differ by a coboundary.
We set \(C^{-1}=0\) and \(d^{-1}=0\), so \(H^0=\ker d^0\).
The degree-\(q\) \emph{sheaf Betti number} of \(Y\) is
\(\dim H^q(Y;\mathcal F)\), the maximum number of linearly
independent classes in this space.

\subsection{Persistent sheaf cohomology}\label{sec_persistent_sheaf_cohomology}

Let \(X\) be a subcomplex of \(Y\) with the inherited vertex order,
and write \(X_q\) for its set of \(q\)-simplices. Along the inclusion
\(\iota:X\hookrightarrow Y\), the pullback sheaf
\(\mathcal F\vert_X=\iota^*\mathcal F\) inherits the stalks and
restriction maps of \(\mathcal F\) on \(X\)~\citep[Def.~2.2 and Example~2.2]{wei2025}.
Write \(d_Y^q\) for \(d^q\) on \(Y\) and \(d_X^q\) for the coboundary on \(X\).

The \emph{persistent} degree-\(q\) classes on \(X\) are those with
representatives that extend to cocycles on \(Y\). To find the dimension
of this subspace, we use the \emph{coordinate projection}
\[
  \pi_q:C^q(Y;\mathcal F)\longrightarrow C^q(X;\mathcal F\vert_X),
  \qquad x\longmapsto x|_X.
\]
A cocycle \(u\) on \(X\) extends to a cocycle on \(Y\) precisely when
there is a cochain \(z\) on \(Y\) satisfying \(\pi_q z=u\) and \(d_Y^q z=0\).
The first equation fixes the values on \(X\), so the question is whether
we can choose values outside \(X\) that make the second equation hold.

Since \(X\) is a subcomplex with inherited sheaf maps,
\(d_X^q\pi_q=\pi_{q+1}d_Y^q\). The projections form a cochain map
\(\pi\), preserving cocycles and coboundaries. The inclusion
\(\iota:X\hookrightarrow Y\) therefore induces the pullback on
cohomology~\citep[\S4.1]{russold2022persistent}
\[
  \pi^{\bullet}:=H^q(\pi):H^q(Y;\mathcal F)\longrightarrow H^q(X;\mathcal F\vert_X),
  \qquad [z]\longmapsto[\pi_qz],
\]
where \(z\) is a cocycle and \([z]\) denotes its cohomology class.
Changing \(z\) by a coboundary changes \(\pi_qz\) by a coboundary,
so this map is well-defined. The degree \(q\) is implicit in \(\pi^{\bullet}\).

The image of \(\pi^{\bullet}\) is the subspace of
\(H^q(X;\mathcal F\vert_X)\) consisting of classes that extend to
\(Y\)~\citep[Def.~3.3]{yegnesh2016persistence}.
Its dimension is the \emph{persistent sheaf Betti number}~\citep[\S3.2]{wei2025}
\[
  \beta_q^{X\hookrightarrow Y}
  =\dim\operatorname{im}\pi^{\bullet}
  =\operatorname{rank}\pi^{\bullet}.
\]
The superscript \(X\hookrightarrow Y\) records the inclusion of complexes,
while the map on cohomology runs in the reverse direction. When \(X=Y\),
the pullback is the identity and we recover the sheaf Betti number of \(Y\).

For the scalar constant sheaf, with one-dimensional stalks and
identity restriction maps, pullback on
cohomology is the algebraic dual of the inclusion-induced map on
homology~\citep[\S3.1]{hatcher2002}. These maps have equal rank, so this
definition recovers the usual persistent Betti number over the chosen
field~\citep{desilva2011dualities}.

Every representative \(x\) of a class in \(\operatorname{im}\pi^{\bullet}\)
has the form \(x=\pi_q z+d_X^{q-1}a\) for a cocycle \(z\) on \(Y\)
and a \((q-1)\)-cochain \(a\) on \(X\).
Extend \(a\) by zero outside \(X\) to obtain a cochain \(\tilde a\) on \(Y\).
Then \(z+d_Y^{q-1}\tilde a\) is still a cocycle on \(Y\) and projects to
\(x\) because coordinate projection commutes with the coboundary.

\subsection{The persistent sheaf Laplacian and its kernel}\label{sec_persistent_sheaf_laplacian_weiwei}

Adding a coboundary on \(X\) preserves a cocycle's class and its ability to
extend to \(Y\). We seek a Laplacian on \(C^q(X;\mathcal F\vert_X)\) with one
kernel representative per persistent class, so its kernel dimension is
\(\beta_q^{X\hookrightarrow Y}\).
To select these representatives, we equip each stalk on \(Y\) with an
inner product. The stalks on \(X\) inherit these inner products.
We pair two cochains by summing the inner products of their corresponding
stalk components. The adjoint \(\pi_q^\dagger\) of the coordinate projection
is then the \emph{coordinate inclusion}. It extends a cochain on \(X\)
to \(Y\) by setting its values outside \(X\) to zero. Thus
\(\pi_q\pi_q^\dagger=I\) on \(C^q(X;\mathcal F\vert_X)\), and
\(\pi_q^\dagger\pi_q\) is the orthogonal projector onto cochains on \(Y\)
supported in \(X\).

On \(X\) or \(Y\), write \(d^q:C^q\to C^{q+1}\) for the coboundary.
The cochain inner products give its adjoint \((d^q)^{\dagger}:C^{q+1}\to C^q\).
The ordinary sheaf Laplacian
\[
  \Delta_q
  =\underbrace{(d^q)^{\dagger}d^q}_{\Delta_{q,\mathrm{up}}}
   +\underbrace{d^{q-1}(d^{q-1})^{\dagger}}_{\Delta_{q,\mathrm{down}}}
\]
is positive semidefinite. The finite-dimensional Hodge theorem gives each
degree-\(q\) cohomology class a unique representative in
\(\ker\Delta_q\)~\citep[Thm.~3.1]{hansen2019}.
This cochain is called the \emph{harmonic representative} of its class
and is characterized by being orthogonal to every coboundary.

On \(X\), the persistent up term vanishes exactly on cochains extending
to cocycles on \(Y\). Both Laplacians use the down term \(\Delta_{q,\mathrm{down}}^X\).
Its kernel is the orthogonal complement of the coboundaries. Orthogonal
projection onto it selects one representative per class.

Fix a \(q\)-cochain \(x\) on \(X\). Every extension of \(x\) to \(Y\)
has the form \(z=\pi_q^\dagger x+w\), where \(w\in\ker\pi_q\) is
supported outside \(X\). The correction \(w\) adds \(d_Y^q w\) to the
coboundary \(d_Y^q\pi_q^\dagger x\) of the zero extension.
These changes form the linear subspace \(d_Y^q(\ker\pi_q)\), so \(x\)
extends to a cocycle exactly when the component of the initial
coboundary orthogonal to that subspace vanishes.
This orthogonal complement is the constraint subspace of the persistent
sheaf Laplacian~\citep[\S3.2]{wei2025}. By adjointness, a
\((q+1)\)-cochain \(y\) is orthogonal to every such \(d_Y^q w\) exactly
when \((d_Y^q)^\dagger y\) is supported on \(X\). Identifying
\(C^q(X;\mathcal F\vert_X)\) with its image under \(\pi_q^\dagger\), we have
\[
  \Theta_{X\hookrightarrow Y}^{q+1}
  =\{\,y\in C^{q+1}(Y;\mathcal F):
          (d_Y^q)^{\dagger}y\in C^q(X;\mathcal F\vert_X)\,\},
\]
with its inherited inner product. This subspace need not be a coordinate
subspace associated with a subcomplex.

The \emph{persistent coboundary} sends \(x\) to the orthogonal projection
of \(d_Y^q\pi_q^\dagger x\) onto this subspace. Equivalently, it is the
adjoint of the \emph{constrained codifferential}~\citep[\S3.2, p.~454]{wei2025},
\begin{equation}\label{eq_persistent_coboundary}
  d_{X\hookrightarrow Y}^q
  =\left(\pi_q(d_Y^q)^\dagger\big|_{\Theta_{X\hookrightarrow Y}^{q+1}}\right)^\dagger
  : C^q(X;\mathcal F\vert_X)\longrightarrow\Theta_{X\hookrightarrow Y}^{q+1}.
\end{equation}
Thus \(d_{X\hookrightarrow Y}^q x=0\) exactly when \(x\) extends to a
cocycle on \(Y\).

When \(x\) is a cocycle on \(X\), the projected vector represents the
obstruction to extension in relative cohomology. The relative cochains
\(C^k(Y,X;\mathcal F)=\ker\pi_k\) are those that vanish on
\(X\)~\citep[\S2.2.2]{hansen2019}.
For any cochain extension \(z\) of \(x\) to \(Y\), \(d_Y^q z\) is a
relative cocycle since \(\pi_{q+1}d_Y^q z=d_X^q x=0\).
The extensions of \(x\) form the coset \(z+\ker\pi_q\), so their
coboundaries are precisely the representatives of
\([d_Y^q z]\in H^{q+1}(Y,X;\mathcal F)\).
A cocycle extension therefore exists if and only if \(d_Y^q z\) is
exact in the relative cochain complex. By removing the component in
\(d_Y^q(\ker\pi_q)\), the projection selects \(d_{X\hookrightarrow Y}^q x\)
as the unique representative of this class orthogonal to all relative
coboundaries.

To incorporate this extension test into the ordinary sheaf Laplacian
on \(X\), we replace \(d_X^q\) by \(d_{X\hookrightarrow Y}^q\) in the
up term and leave the down term unchanged. This gives the persistent
sheaf Laplacian~\citep[\S3.2]{wei2025} on \(C^q(X;\mathcal F\vert_X)\)
\[
  \Delta_q^{X\hookrightarrow Y}
  =\underbrace{(d_{X\hookrightarrow Y}^q)^{\dagger}d_{X\hookrightarrow Y}^q}_{\Delta_{q,\mathrm{up}}^{X\hookrightarrow Y}}
   +\underbrace{d_X^{q-1}(d_X^{q-1})^{\dagger}}_{\Delta_{q,\mathrm{down}}^X}.
\]
When \(X=Y\), the constraint space is all of
\(C^{q+1}(X;\mathcal F\vert_X)\), so the operator reduces to the ordinary
Laplacian \(\Delta_q^X\).
\Cref{sec_constraint_kernel} gives the projector and Schur complement
formulas for the persistent up term.
We keep the sheaf implicit in the Laplacian notation when fixed and write
\(\Delta_q^{X\hookrightarrow Y}(\mathcal F)\)
when comparing coefficients. Both terms are positive semidefinite, so the
kernel of their sum is the intersection of their kernels. Sending each
cochain in this intersection to its class gives the following
isomorphism~\citep{wei2025}.

\begin{theoremstar}\label{thm_persistent_nullity}
For every \(q\), \(\ker\Delta_q^{X\hookrightarrow Y}\cong\operatorname{im}\big(H^{q}(Y;\mathcal{F})\xrightarrow{\pi^{\bullet}} H^{q}(X;\mathcal F\vert_X)\big)\), hence

\[\beta_q^{X\hookrightarrow Y}=\dim\ker\Delta_q^{X\hookrightarrow Y}=\operatorname{nullity}\big(\Delta_q^{X\hookrightarrow Y}\big).\]
\end{theoremstar}

\section{Quantum algorithm}\label{sec_quantum_algorithm}

The persistent sheaf Betti number \(\beta_q^{X\hookrightarrow Y}\) counts the
independent degree-\(q\) classes on \(X\) that extend to \(Y\). Their harmonic
representatives span the kernel of the persistent sheaf Laplacian.

To describe the size of this kernel within the full cochain space, fix \(0\le q\le n-2\)
and assume that the degree-\(q\) cochain space on \(X\) has positive dimension
\[
  N=\dim C^q(X;\mathcal F\vert_X)
  =\sum_{\sigma\in X_q}\dim\mathcal F(\sigma)>0.
\]
The kernel's relative dimension in this space is \(p=\beta_q^{X\hookrightarrow Y}/N\).
This is the normalized persistent sheaf Betti number that we estimate.

\subsection{Reduction to a kernel measurement}\label{sec_algorithm_summary}\label{sec_the_persistent_sheaf_laplacian_as_a_shorted_operator}

We can estimate \(p\) by recording how often a two-outcome measurement
accepts in independent trials. Let \(P_\Delta\) denote the orthogonal
projector onto \(\ker\Delta_q^{X\hookrightarrow Y}\). The input to this
measurement is the maximally mixed state \(\rho_q^X=I/N\) on
\(C^q(X;\mathcal F\vert_X)\).
To see why this input works, extend an orthonormal basis of the kernel
to one of the full cochain space. Each basis vector has weight \(1/N\),
and the measurement accepts the kernel basis vectors and rejects the
rest. Its ideal acceptance probability is therefore
\begin{equation}\label{eq_ideal_readout}
  \operatorname{tr}(P_\Delta\rho_q^X)
  =\frac{\operatorname{rank}P_\Delta}{N}
  =\frac{\beta_q^{X\hookrightarrow Y}}{N}=p.
\end{equation}

To realize the measurement in \cref{eq_ideal_readout}, we seek a map \(T\)
satisfying \(T^\dagger T=\Delta_q^{X\hookrightarrow Y}\). For any such map,
the identity \(\|Tx\|^2=\langle x,\Delta_q^{X\hookrightarrow Y}x\rangle\)
gives \(\ker T=\ker\Delta_q^{X\hookrightarrow Y}\). Thus \(P_\Delta=P_{\ker T}\),
and we can approximate \(P_\Delta\) by filtering for singular value zero on the
input space of \(T\). We construct \(T\) by stacking the persistent
coboundary from \cref{eq_persistent_coboundary}, expressed in ambient
coordinates, with the codifferential on \(X\).

\subsubsection{The shorted operator and its projector form}\label{sec_constraint_kernel}\label{sec_shorted_relation}

Group the \(q\)-simplices of \(Y\) according to whether they belong to
\(X\). Their stalks give the orthogonal decomposition
\[
 C^q(Y;\mathcal F)
 =C^q(X;\mathcal F\vert_X)
 \oplus\bigoplus_{\substack{\sigma\in Y\setminus X\\\dim\sigma=q}}
 \mathcal F(\sigma).
\]
Let \(\pi_{Y\setminus X}\) be the coordinate projection onto the second
summand. Its adjoint inserts these outside coordinates into
\(C^q(Y;\mathcal F)\), with zeros on \(X\).

Write \(\delta^q=(d_Y^q)^\dagger\) for the \emph{codifferential} on \(Y\).
The \emph{constraint map} \(\pi_{Y\setminus X}\delta^q\) sends a
\((q+1)\)-cochain \(y\) to the coordinates of \(\delta^q y\) outside \(X\).
These coordinates vanish exactly when \(\delta^q y\) is supported on \(X\),
the defining condition for \(y\in\Theta\). Thus
\begin{equation}\label{eq_constraint_kernel}
 \Theta_{X\hookrightarrow Y}^{q+1}
 =\ker(\pi_{Y\setminus X}\delta^q)
 =\big(\operatorname{im}(d_Y^q\pi_{Y\setminus X}^{\dagger})\big)^\perp.
\end{equation}
The last equality follows by adjointness. Let \(P_\Theta\) be the
orthogonal projector onto this kernel. In \cref{eq_persistent_coboundary},
taking the adjoint turns the restriction of the domain to \(\Theta\)
into projection of the output onto \(\Theta\). With its output viewed in
\(C^{q+1}(Y;\mathcal F)\), the persistent coboundary therefore acts by
\(d_{X\hookrightarrow Y}^q x=P_\Theta d_Y^q\pi_q^{\dagger}x\).

The Gram operator of this factor is the persistent up Laplacian.
The following lemma expresses it as a Schur complement of
the ambient up Laplacian. This shorted-operator identity is
classical~\citep{anderson1975}, and its combinatorial persistent case
is known~\citep[Thm.~4.6]{memoli2022}. For real stalks, the sheaf case
follows by applying the Schur restriction formula~\citep[Prop.~10]{gulen2023}
to \(\delta^q\) and the subspace of \(q\)-cochains supported on \(X\).

\begin{samepage}
\begin{lemma}[sheaf shorted operator]\label{lem_shorted}
With the orthogonal decomposition above, write
\[
 \Delta_{q,\mathrm{up}}^Y=\delta^q(\delta^q)^\dagger
 =\begin{pmatrix}A&B\\B^\dagger&D\end{pmatrix},
\]
where
\[
\begin{aligned}
 A&=\pi_q(d_Y^q)^\dagger d_Y^q\pi_q^{\dagger},\\
 B&=\pi_q(d_Y^q)^\dagger d_Y^q\pi_{Y\setminus X}^{\dagger},\\
 D&=\pi_{Y\setminus X}(d_Y^q)^\dagger d_Y^q\pi_{Y\setminus X}^{\dagger}.
\end{aligned}
\]
Then the persistent up sheaf Laplacian is the generalized Schur
complement (shorted operator) \(\Delta_{q,\mathrm{up}}^Y\big/D\),
with the equivalent forms
\[
 \begin{aligned}
 \Delta_{q,\mathrm{up}}^{X\hookrightarrow Y}
 &=A-BD^+B^\dagger\\
 &=\pi_q(d_Y^q)^\dagger P_\Theta d_Y^q\pi_q^{\dagger}\\
 &=(P_\Theta d_Y^q\pi_q^{\dagger})^\dagger(P_\Theta d_Y^q\pi_q^{\dagger}).
 \end{aligned}
\]
Here \(D^+\) is the Moore--Penrose pseudoinverse. The identity holds
for arbitrary stalk dimensions, restriction maps, and inner products.
The range condition on \(B\) is automatic for these Gram blocks.
\end{lemma}
\end{samepage}

The proof in \cref{app_shorted_proof} covers both real and complex stalks.
To apply the persistent coboundary in the last formula, we take the
ambient coboundary of the zero extension and project onto the kernel in
\cref{eq_constraint_kernel}. This avoids computing \(D^+\) or choosing
a basis for \(\Theta\).

\subsubsection{A factor of the persistent Laplacian}\label{sec_rectangular_factor}

The stacked map is
\begin{equation}\label{eq_rectangular_factor}
 T:=\begin{pmatrix}P_\Theta d_Y^q\pi_q^{\dagger}\\[4pt] (d_X^{q-1})^\dagger\end{pmatrix}
 :C^q(X;\mathcal F\vert_X)\longrightarrow
 C^{q+1}(Y;\mathcal F)\oplus C^{q-1}(X;\mathcal F\vert_X).
\end{equation}
The \emph{up factor} \(P_\Theta d_Y^q\pi_q^{\dagger}\) is the persistent
coboundary in ambient coordinates, and the \emph{down factor}
\((d_X^{q-1})^\dagger\) is the codifferential on \(X\).
At \(q=0\), only the up factor is present.

\begin{figure}[htbp]
\centering
\colorlet{figureink}{black!80}
\colorlet{figureaccent}{black}
\resizebox{\JournalFigureWidth}{!}{\begin{tikzpicture}[
  every node/.style={font=\normalsize\sffamily,align=center,
    text=figureink,inner sep=2pt,outer sep=0pt},
  heading/.style={anchor=west},
  input dot/.style={circle,fill=figureaccent,inner sep=0pt,minimum size=3.3pt},
  axis/.style={->,draw=figureink!60,line width=0.5pt,
    >={Stealth[length=1.25mm,width=0.9mm]}},
  vector/.style={->,line width=0.8pt},
  >={Stealth[length=1.6mm,width=1.1mm]}]
\path[use as bounding box] (0,0.25) rectangle (14.5,-5.02);
\node[heading] at (0,0)
  {\textbf{(a)}\quad Reduce the coboundary to its residual};
\node[heading] at (0.74,-0.6)
  {Projector \(P_\Theta\) on \(C^{q+1}(Y;\mathcal F)\)};

\begin{scope}[yshift=-0.3cm]
\coordinate (origin) at (2.85,-3.5);
\coordinate (coboundary) at (5.9,-1.65);
\coordinate (residual) at (2.85,-1.65);
\draw[axis] (2.45,-3.5) -- (6.35,-3.5);
\node[anchor=north] at (6.35,-3.62) {\(\Theta^\perp\)};
\draw[axis] (2.85,-3.9) -- (2.85,-0.95);
\node[anchor=east] at (2.73,-0.95) {\(\Theta\)};
\draw[figureink!60,line width=0.5pt]
  (3.05,-3.5) -- (3.05,-3.7) -- (2.85,-3.7);
\draw[vector,figureink!70,densely dashed,line width=0.6pt,
  shorten >=1.5pt,shorten <=1.5pt] (coboundary) -- (residual);
\node[anchor=south] at (4.375,-1.53) {Choose \(w\)};
\draw[vector,figureink] (origin) -- (coboundary);
\draw[vector,figureaccent,line width=1.2pt] (origin) -- (residual);
\node[inner sep=1pt] (coboundary-label) at (5.9,-0.84)
  {\(d_Y^q\pi_q^{\dagger}x\)};
\node[anchor=east,inner sep=0.5pt] (input-mapsto)
  at ([xshift=-1.5pt]coboundary-label.west) {\(\mapsto\)};
\node[anchor=east,draw=figureink!50,line width=0.5pt,rounded corners=1pt,
  inner xsep=3pt,inner ysep=1.6pt] (input-tag)
  at ([xshift=-2pt]input-mapsto.west) {Input \(x\)\hspace{6pt}};
\node[input dot] at ([xshift=-3.5pt]input-tag.east) {};
\draw[figureink!55,line width=0.5pt] (coboundary-label.south)
  -- ([yshift=2pt]coboundary);
\node[anchor=east,text=figureaccent] at (2.58,-2.25)
  {\(P_\Theta d_Y^q\pi_q^{\dagger}x\)};
\node[anchor=east,text=figureaccent] at (2.58,-2.9)
  {Residual};
\fill[figureink] (origin) circle[radius=0.65pt];
\node[anchor=north east] at (2.73,-3.62) {\(0\)};
\end{scope}

\begin{scope}[xshift=7.5cm]
\node[heading] at (0,0)
  {\textbf{(b)}\quad Reduce the cochain to its harmonic part};
\node[heading] at (0.74,-0.6)
  {Projector \(P_\Delta=P_{\ker T}\) on \(C^q(X;\mathcal F\vert_X)\)};
\begin{scope}[yshift=-1cm,yscale=0.8]
\coordinate (kernel-left) at (2.1,-3.17);
\coordinate (kernel-right) at (4.9,-2.33);
\coordinate (extension-back-left) at (1.1,-2.92);
\coordinate (extension-back-right) at (3.9,-2.08);
\coordinate (extension-front-left) at (3.1,-3.42);
\coordinate (extension-front-right) at (5.9,-2.58);
\filldraw[fill=figureink!8,draw=figureink!60,line width=0.5pt]
  (kernel-left) -- (kernel-right) --
  (extension-back-right) -- (extension-back-left) -- cycle;
\filldraw[fill=figureink!24,draw=figureink!60,line width=0.5pt]
  (2.1,-4.02) -- (4.9,-3.18) --
  (4.9,-1.48) -- (2.1,-2.32) -- cycle;
\draw[figureink!45,densely dashed,line width=0.5pt]
  (2.1,-2.62) -- (extension-back-right) -- (kernel-right);
\filldraw[fill=figureink!8,draw=figureink!60,line width=0.5pt]
  (kernel-left) -- (kernel-right) --
  (extension-front-right) -- (extension-front-left) -- cycle;
\draw[figureaccent,line width=1.8pt] (kernel-left) -- (kernel-right);
\coordinate (coboundary-anchor) at (4.3,-1.93);
\coordinate (extension-anchor) at (5.3,-2.76);
\coordinate (input-cochain) at (1.65,-1.88);
\draw[figureink!75,densely dotted,line cap=round,line width=0.55pt]
  (input-cochain) -- (1.65,-2.90);
\draw[figureaccent!75,line width=0.5pt]
  (kernel-right) -- (5.4,-2.06);
\node[anchor=west,text=figureaccent] at (5.5,-2.06)
  {\(\ker T\)};
\end{scope}
\node[input dot] at (input-cochain) {};
\node[anchor=east,xshift=-2pt] at (input-cochain) {\(x\)};
\node at (3.5,-1.2) {Orthogonal to coboundaries};
\node at (3.5,-1.75)
  {\((d_X^{q-1})^\dagger x=0\)};
\draw[figureink!60,line width=0.5pt]
  (3.75,-2.06) -- (coboundary-anchor);
\end{scope}
\node (membership) at (7.25,-4.80)
  {The residual in (a) is zero \(\quad\Longleftrightarrow\quad\)
   the input \(x\) lies on the light plane in (b)};
\draw[figureink!60,line width=0.5pt]
  (extension-anchor) -- ([xshift=-1cm]membership.north east);
\end{tikzpicture}}
\caption{In this schematic, the boxed input in (a) and the marked point in (b)
denote the same cochain \(x\in C^q(X;\mathcal F\vert_X)\).
(a) The diagonal arrow represents \(d_Y^q\pi_q^{\dagger}x\), the coboundary
of the zero extension of \(x\). Each \(w\in\ker\pi_q\) contributes
\(d_Y^q w\in\Theta^\perp\), where \(\Theta=\Theta_{X\hookrightarrow Y}^{q+1}\).
The dashed arrow shows the contribution that cancels the horizontal component,
leaving the vertical residual \(P_\Theta d_Y^q\pi_q^{\dagger}x\), the up factor
applied to \(x\).
(b) The residual drawn in (a) is nonzero, so the marked \(x\) lies outside
the light plane of cochains that extend to cocycles on \(Y\).
For \(q\ge1\), \(T\) stacks the up and down factors as in
\cref{eq_rectangular_factor}. The projector \(P_\Delta=P_{\ker T}\)
retains the component of \(x\) in their common kernel (black line).
By \cref{eq_rectangular_gram}, this kernel is the persistent harmonic
space. Measuring \(P_\Delta\) on the maximally mixed input \(I/N\) gives outcome
one with probability \(\dim\ker T/N=\beta_q^{X\hookrightarrow Y}/N=p\),
the normalized persistent sheaf Betti number}
\label{fig:projector_geometry}
\end{figure}
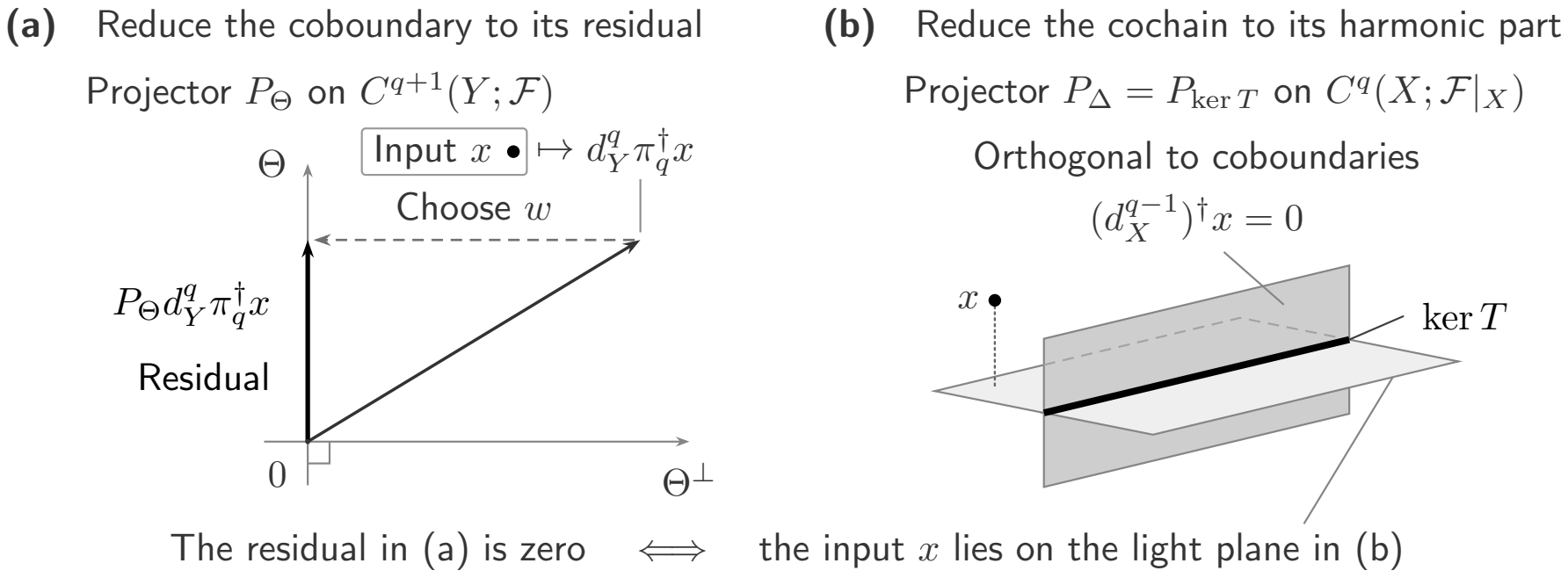

The factors have orthogonal output spaces, so their Gram operators add.
Using \cref{lem_shorted} for the up factor and the defining sum for the
persistent sheaf Laplacian~\citep[\S3.2, p.~454]{wei2025} gives
\begin{equation}\label{eq_rectangular_gram}
 T^\dagger T
 =\underbrace{\pi_q(d_Y^q)^{\dagger} P_\Theta d_Y^q\pi_q^{\dagger}}_{\Delta_{q,\mathrm{up}}^{X\hookrightarrow Y}}
   +\underbrace{d_X^{q-1}(d_X^{q-1})^\dagger}_{\Delta_{q,\mathrm{down}}^X}
 =\Delta_q^{X\hookrightarrow Y}.
\end{equation}
The map \(T\) in \cref{eq_rectangular_factor} therefore has the kernel
projector required by \cref{eq_ideal_readout}.
For an input cochain \(x\), \cref{fig:projector_geometry} shows the
residual \(P_\Theta d_Y^q\pi_q^{\dagger}x\) and the subspace \(\ker T\)
onto which \(P_\Delta\) projects \(x\).

By \cref{eq_rectangular_gram}, the positive singular values of \(T\)
are the square roots of the positive eigenvalues of \(\Delta_q^{X\hookrightarrow Y}\).

\subsection{Input model and promises}\label{sec_input_model_oracles}

To estimate \(p=\beta_q^{X\hookrightarrow Y}/N\) by the kernel
measurement of \cref{sec_algorithm_summary}, the algorithm must prepare
the maximally mixed state on the degree-\(q\) cochains of \(X\) and
approximate the projector onto \(\ker T\). Local queries identify the
valid cochain coordinates and supply the restriction-map entries used
to construct \(T\). The fraction of valid coordinates governs the cost
of state preparation, and bounds on the spectral gaps determine how
finely the filters must resolve singular values.

\subsubsection{Local input access}\label{sec_local_input_access}

In the simplex membership model~\citep[Sec.~4]{hayakawa2022}, a query
asks whether a given vertex set is a simplex of the complex. Here an
\emph{oracle} for a classical function \(f\) is a supplied unitary acting
on basis states by \(|a\rangle|z\rangle\mapsto|a\rangle|z\oplus f(a)\rangle\),
where \(\oplus\) denotes bitwise exclusive OR (XOR). A zeroed answer register
receives the bit string \(f(a)\), and linearity extends the query to
superpositions of labels. For sheaf coefficients, we also query stalk
dimensions and individual entries of facet restriction maps. The row
and column labels use an efficiently indexed orthonormal basis
\(\{e_j^\sigma\}_{0\le j<\dim\mathcal F(\sigma)}\) in each stalk.
In these bases the adjoint of a restriction map is its conjugate
transpose. Maps given in nonorthonormal bases must be converted before
they are queried.

A supplied integer \(d_{\max}\ge1\) bounds all stalk dimensions on \(Y\).
A register of \(\lceil\log_2 d_{\max}\rceil\) qubits therefore provides
\(R=2^{\lceil\log_2 d_{\max}\rceil}\) labels per stalk. The input also
supplies a positive upper bound \(\zeta\) on \(\|\mathcal F\|_{\max}\),
the largest operator norm among facet restriction maps (zero if there
are none). The algorithm uses three oracle families.
\begin{enumerate}
\item
  \textbf{Membership oracles} \(O_q^X,O_{q+1}^Y\) coherently
  mark whether a vertex-subset label belongs to \(X_q\) or
  \(Y_{q+1}\), respectively. Write \(f_X(\sigma)=1\) for
  \(\sigma\in X_q\) and \(0\) otherwise. Since \(X\subseteq Y\) and
  \(Y\) is closed under faces, these two queries suffice for all
  membership tests in the operator construction (\cref{app_membership_access}).
\item
  \textbf{Stalk-dimension oracle} \(O_{\dim}\) coherently returns the
  exact integer \(\dim\mathcal F(\sigma)\) for \(\sigma\in Y\).
  Membership predicates exclude other vertex-subset labels wherever
  dimensions are used, so their answers may be any integer in \([0,d_{\max}]\).
\item
  \textbf{Restriction map oracle} \(O_{\mathcal F}\). A facet pair
  \(\sigma\trianglelefteq\tau\) in \(Y\) selects a restriction map
  with \(\dim\mathcal F(\tau)\) rows and \(\dim\mathcal F(\sigma)\)
  columns. At zero-based row \(i\) and column \(j\), the scaled entry is
  \(a_{ij}=\langle e_i^\tau|\mathcal F_{\sigma\trianglelefteq\tau}
  |e_j^\sigma\rangle/\zeta\). A query \((\sigma,\tau,i,j)\) returns
  the bit string for its fixed-point approximation \(\widetilde a_{ij}\)
  (\cref{eq_restriction_value_oracle}). If \(i\ge\dim\mathcal F(\tau)\) or
  \(j\ge\dim\mathcal F(\sigma)\), then \(a_{ij}=\widetilde a_{ij}=0\).
  The exact maps compose along chains of faces. The oracle truncates
  the real and imaginary parts of each scaled entry toward zero to
  \(b\) fractional binary digits, so
  \(|\widetilde a_{ij}|\le|a_{ij}|\le1\). The error budget in
  \cref{sec_error_budget} specifies the required precision \(b\).
\end{enumerate}

In the coboundary \(d_Y^q\), each \(\tau\in Y_{q+1}\) indexes a block
row and each \(\sigma\in Y_q\) a block column. The \((\tau,\sigma)\)
block is \([\sigma:\tau]\mathcal F_{\sigma\trianglelefteq\tau}\) when
\(\sigma\) is a facet of \(\tau\) and zero otherwise. To encode the
adjoint \(\delta^q=(d_Y^q)^\dagger\), the circuit multiplies the conjugate
of the returned entry by the incidence sign computed from the vertex
labels (\cref{sec_codifferential_block_encoding}). For state
preparation, \(O_q^X\) and \(O_{\dim}\) select the column coordinates
\((\sigma,j)\) of \(d_Y^q\) that are valid on \(X\).

\subsubsection{Assumed bounds for state preparation and kernel filtering}\label{sec_valid_coordinates}\label{sec_promises}

The estimator uses numerical bounds supplied with the input to schedule
state preparation and set the resolution of its two filters.
In the system register, \(n\) qubits encode the simplex label \(\sigma\)
and \(\lceil\log_2 d_{\max}\rceil\) qubits encode the stalk index
\(0\le j<R\). Each valid pair \((\sigma,j)\) labels one basis vector of
\(C^q(X;\mathcal F\vert_X)\). We identify this cochain space with the
span of those vectors in the register,
\[
 V=\operatorname{span}\{\,|\sigma,j\rangle:
       \sigma\in X_q,\ 0\le j<\dim\mathcal F(\sigma)\,\}.
\]
The remaining labels are padding, including out-of-range stalk indices
over simplices of \(X_q\). A zero-dimensional stalk contributes no valid
label, and for \(d_{\max}=1\) the stalk register is empty.

State preparation starts in a uniform superposition over the
\(\binom n{q+1}\) simplex labels of Hamming weight \(q+1\) and the
\(R\) stalk indices. The \(N=\dim V\) valid pairs therefore have total
probability
\begin{equation}\label{eq_valid_density}
 \xi_{q,\mathcal F}^{X}:=\frac{N}{R\binom n{q+1}}.
\end{equation}
The first promise \textbf{(P1)} supplies an inverse-polynomial lower bound
\(0<\underline\xi_{\mathcal F}\le\xi_{q,\mathcal F}^{X}\) on this density.
The circuit uses that bound to set the number of fixed-point amplification
steps for preparing the maximally mixed state \(\rho_q^X=I_V/N\).

Once the mixed state has been prepared on \(V\), the algorithm must
approximate the projector onto \(\ker T\). The scales used to encode
the maps depend on \(d_{\max}\) and \(\zeta\) from
\cref{sec_local_input_access}, and \textbf{(P2)} requires both to grow
at most polynomially in \(n\).

The constraint filter approximates \(P_\Theta\) for the up factor of \(T\).
By \cref{eq_constraint_kernel}, a \((q+1)\)-cochain \(y\) on \(Y\) lies
in \(\Theta\) exactly when \(\delta^q y\) vanishes outside \(X\).
The filter must therefore separate zero from the positive singular values
of \(\pi_{Y\setminus X}\delta^q\). Their squares are the positive eigenvalues
of \((\pi_{Y\setminus X}\delta^q)(\pi_{Y\setminus X}\delta^q)^\dagger\).
The smallest of these is the \emph{constraint gap} \(\gamma_{\min}\), for
which \textbf{(P3)} supplies an inverse-polynomial lower bound
\(0<\underline\gamma\le\gamma_{\min}\).

The Laplacian kernel filter then selects \(\ker T\), the subspace whose relative
dimension the algorithm estimates. The \emph{persistent Laplacian gap}
\(\lambda_{\min}\) is the smallest positive eigenvalue of
\(\Delta_q^{X\hookrightarrow Y}=T^\dagger T\),
and \textbf{(P4)} supplies an inverse-polynomial lower bound
\(0<\underline\lambda\le\lambda_{\min}\). Before normalization, the
positive singular values of the constraint map are at least
\(\sqrt{\underline\gamma}\), and those of \(T\) are at least
\(\sqrt{\underline\lambda}\). If either map is zero,
we set its gap to \(1\).
In particular, a zero constraint map gives \(P_\Theta=I\) on
\(C^{q+1}(Y;\mathcal F)\).

The estimation guarantee is conditional on the following four input promises.
\begin{description}
\item[\normalfont\bfseries (P1)] Valid-basis density \(\xi_{q,\mathcal F}^{X}\ge\underline\xi_{\mathcal F}\).
\item[\normalfont\bfseries (P2)] Polynomial upper bounds \(d_{\max},\zeta\) on stalk dimensions and restriction-map norms.
\item[\normalfont\bfseries (P3)] Constraint gap \(\gamma_{\min}\ge\underline\gamma\).
\item[\normalfont\bfseries (P4)] Persistent Laplacian gap \(\lambda_{\min}\ge\underline\lambda\).
\end{description}
Conservative inverse-polynomial lower bounds suffice. When tight up to
constant factors, they give the same asymptotic cost as the true density
and gaps.
For the kernel measurement, (P1) sets the amplification needed to
prepare the mixed cochain state, and (P2)--(P4) set the scales of the
nested filters used to encode the projector onto \(\ker T\).

\subsection{Quantum algorithm and its guarantee}\label{sec_main_theorem}\label{sec_algorithm_pseudocode}

We give a quantum algorithm for estimating the normalized persistent
sheaf Betti number \(p=\beta_q^{X\hookrightarrow Y}/N\) from the local
oracles of \cref{sec_input_model_oracles}. By \cref{eq_ideal_readout},
the ideal kernel measurement on the maximally mixed cochain state accepts
with probability \(p\). \Cref{alg_normalized_betti} builds a circuit that
approximates this measurement and returns the fraction of accepted trials
as its estimate. Under (P1)--(P4), \cref{thm_main} gives query and qubit
bounds for achieving additive error at most \(\varepsilon\) with probability
at least \(1-\eta\), both by sampling and by coherent amplitude estimation.

\begin{algorithm}[H]
\caption{Estimation of a normalized persistent sheaf Betti number}
\label{alg_normalized_betti}
\begin{algorithmic}[1]
\algtext*{EndFor}
\Require Degree \(0\le q\le n-2\); oracles and supplied bounds
as in \cref{sec_input_model_oracles}, under (P1)--(P4);
additive error \(\varepsilon>0\) and failure probability \(0<\eta<1\).
\Ensure Estimate \(\widehat p\) satisfying
\(\Pr[|\widehat p-\beta_q^{X\hookrightarrow Y}/N|\le\varepsilon]\ge1-\eta\).
\AlgorithmPart{1}{Construct the circuit for the kernel measurement}
\State \textbf{Encode the required maps}
\(d_Y^q\pi_q^{\dagger}\), \(\pi_{Y\setminus X}\delta^q\), and, for
\(q\ge1\), \((d_X^{q-1})^\dagger\).
\State \textbf{Construct the constraint filter} using \(\underline\gamma\)
to encode \(P_\Theta\).
\State \textbf{Encode the Laplacian factor.} Form \(U_T\) by stacking the
encodings of the up factor \(P_\Theta d_Y^q\pi_q^{\dagger}\) and,
when present, the down factor.
\State \textbf{Construct the Laplacian kernel filter} using \(\underline\lambda\)
to obtain \(U_{P_\Delta}\), an approximate block-encoding of the kernel projector \(P_\Delta\).
\AlgorithmPart{2}{Estimate the acceptance probability}
\State \textbf{Set the repetition count.}
\(m\gets\lceil 2\varepsilon^{-2}\ln(2/\eta)\rceil\).
\For{each independent trial \(\ell=1,\ldots,m\)}
  \State \textbf{Prepare} an approximate purification of \(\rho_q^X=I_V/N\).
  \State \textbf{Initialize} the auxiliary qubits for the projector block to zero, then apply \(U_{P_\Delta}\).
  \State \textbf{Measure} these qubits and set \(z_\ell=1\) if all
  are zero, and \(z_\ell=0\) otherwise.
\EndFor
\State \Return \(\widehat p=m^{-1}\sum_{\ell=1}^{m}z_\ell\).
\end{algorithmic}
\end{algorithm}

The fraction of all-zero outcomes estimates the circuit's acceptance
probability. The error bounds for state preparation and projector
encoding put this probability within \(\varepsilon/2\) of \(p\)
(Appendix~\ref{app_main_proof}), leaving \(\varepsilon/2\) for readout.
\Cref{thm_main} gives the total cost for sampling and for coherent
amplitude estimation using both circuits and their inverses.

\begin{samepage}
\begin{theorem}[normalized persistent sheaf Betti number]\label{thm_main}
Under (P1)--(P4), given \(O_q^{X},O_{q+1}^{Y},O_{\dim},O_{\mathcal F}\),
an additive accuracy \(\varepsilon>0\), and a failure probability
\(0<\eta<1\), there is a quantum algorithm returning an estimate
\(\widehat p\) such that
\[
 \Pr\!\left[
 \left|\widehat p-
 \frac{\beta_q^{X\hookrightarrow Y}}{N}
 \right|\le\varepsilon\right]\ge1-\eta.
\]
Independent sampling uses \(O(\varepsilon^{-2}\log(2/\eta))\)
trials and a total of
\[
 \widetilde O\!\left(\varepsilon^{-2}
 \left[\underline\xi_{\mathcal F}^{-1/2}
 +\chi_\Theta\chi_\Delta
 \right]\right)
\]
oracle calls, including state preparation.
Coherent amplitude estimation uses
\(O(\varepsilon^{-1}\log(2/\eta))\) applications of the complete
preparation and encoding circuit and its inverse, replacing
\(\varepsilon^{-2}\) by \(\varepsilon^{-1}\) in the total oracle bound.
Both methods use \(O(n+\log^{5/2}(2+n/\varepsilon))\) qubits,
excluding workspace internal to the supplied oracle implementations.
For inverse-polynomial target error, this is \(O(n)\).
\end{theorem}
\end{samepage}
\pagebreak[0]

In the query bound, \(\underline\xi_{\mathcal F}^{-1/2}\) accounts for
preparing the mixed state. Applying \(U_{P_\Delta}\) contributes the
product \(\chi_\Theta\chi_\Delta\) because each call to the encoding of
\(T\) in the Laplacian kernel filter uses the constraint filter.
The scales for the filters targeting \(P_\Theta\) and \(P_\Delta\) are
\[
 \chi_\Theta=\max\{1,\alpha_{\mathrm{up}}/\sqrt{\underline\gamma}\},
 \qquad
 \chi_\Delta=\max\{1,\alpha_T/\sqrt{\underline\lambda}\},
\]
where \(\alpha_{\mathrm{up}}\) and \(\alpha_T\) are the encoding
normalizations of the up factor and \(T\),
respectively. With the up and down normalizations
\[
 \alpha_{\mathrm{up}}=\sqrt{(q+2)(n-q-1)}\,d_{\max}\zeta,
 \qquad
 \alpha_{\mathrm{down}}=
 \begin{cases}
  \sqrt{(q+1)(n-q)}\,d_{\max}\zeta,&q\ge1,\\
  0,&q=0,
 \end{cases}
\]
the stacked factor has normalization
\begin{equation}\label{eq_factor_normalization}
\alpha_T=\sqrt{\alpha_{\mathrm{up}}^2+\alpha_{\mathrm{down}}^2}.
\end{equation}
The normalization \(\alpha_{\mathrm{up}}\) also applies to the base
codifferential encoding. These scales use the supplied \(\zeta\).
If \(\|\mathcal F\|_{\max}>0\) and \(\zeta=\Theta(\|\mathcal F\|_{\max})\),
one may substitute \(\|\mathcal F\|_{\max}\) for \(\zeta\) in the
asymptotic estimates. If all facet maps vanish, any positive \(\zeta\)
satisfies the norm bound.

The notation \(\widetilde O\) suppresses logarithmic factors in
dimensions, supplied bounds, accuracy, and confidence.
Under (P1)--(P4), polynomially many queries therefore suffice for
inverse-polynomial additive error at fixed confidence. Each call to
a supplied oracle counts as one query, whether its circuit computes the
answer from the input description or retrieves it by coherent lookup.
Implementing those calls incurs a separate gate cost.
Appendix~\ref{app_resource_details} gives the resource breakdown.

For the constant scalar sheaf, \(N=\lvert X_q\rvert\), so the
target is the usual normalized persistent Betti number.
Appendix~\ref{sec_resource_comparison} compares the query bounds for
scalar and sheaf coefficients at the same additive accuracy.
When \(X=Y\), the theorem estimates
\(\dim H^q(X;\mathcal F\vert_X)/N\), the ordinary sheaf Betti
number normalized by the cochain dimension, under the same input
promises.

Both readouts use \(U_{P_\Delta}\), so their query bounds depend on the cost
of a single application of that circuit. We derive this cost in
\cref{sec_quantum_subroutines} by building the projector encoding from
the local oracles in Part~1 of \cref{alg_normalized_betti}.
\Cref{sec_state_preparation} then combines that encoding with the
mixed cochain input for Part~2.

\subsection{Constructing the projector encoding}\label{sec_quantum_subroutines}\label{sec_parameters}

The four steps of Part~1 build the projector encoding from local
oracles. Both filters act on normalized maps, so the normalization
and the promised gap together determine which singular values each
filter must resolve. \Cref{sec_error_budget} sets the precision of
these operations and bounds their combined error.

In an \((\alpha,a,\varepsilon)\)-block-encoding
of a map \(L\)~\citep{gilyen2019}, the unitary \(U_L\) uses \(a\) auxiliary
qubits, called \emph{signal ancillas}, to select a block. This block satisfies
\begin{equation}\label{eq_block_encoding_contract}
 \bigl\|L-\alpha J_{\mathrm{out}}^\dagger U_L
 J_{\mathrm{in}}\bigr\|\le\varepsilon.
\end{equation}
Here \(J_{\mathrm{in}}\) and \(J_{\mathrm{out}}\) embed the domain
and codomain isometrically into the circuit's state space.
For the usual square encoding, both embeddings append
\(|0^a\rangle\) to the data register. Thus the selected block
approximates \(L/\alpha\) to error \(\varepsilon/\alpha\).
We choose \(\alpha>0\) with \(\|L\|\le\alpha\) for each ideal
target. The symbols \(P_\Theta,T,P_\Delta\) always denote ideal operators;
their circuit encodings may be approximate.

Taking the adjoint of the selected block in \cref{eq_block_encoding_contract}
exchanges the input and output embeddings. Thus \(U_L^\dagger\)
encodes \(L^\dagger\) with the same parameters.
For products, we use separate signal ancillas and the same padded
coordinates for the intermediate space.
The normalization factors multiply and the signal-ancilla counts
add~\citep[Lem.~53]{gilyen2019}. We keep the signal ancillas coherent
until readout.

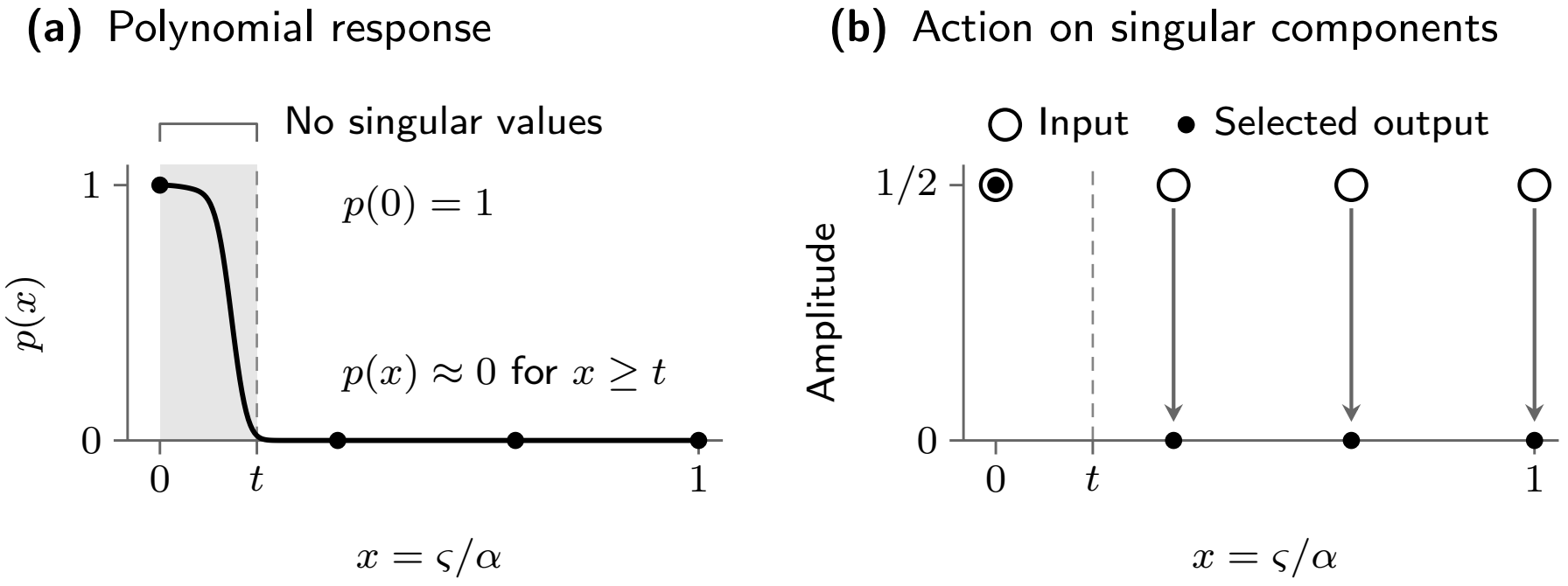
\begin{figure}[htbp]
\centering
\resizebox{\JournalFigureWidth}{!}{\begin{tikzpicture}[
  x=1pt,y=1pt,line join=round,
  declare function={
    taper(\x)=1-(\x)^2;
    kernelresponse(\x)=taper(\x)^4 * (1-(1-taper(\x)^65)^6)^6;
  },
  every node/.style={inner sep=0pt,outer sep=0pt,
    font=\fontsize{8.5bp}{10bp}\selectfont\sffamily},
  heading/.style={anchor=base west,font=\fontsize{9.5bp}{11bp}\selectfont\sffamily},
  axis/.style={line width=.55pt,draw=black!60},
  plot area/.style={shift={(#1pt,32pt)},x=116pt,y=55pt},
  input/.style={circle,draw=black,fill=white,line width=.8pt,minimum size=6.5pt},
  selected/.style={circle,fill=black,minimum size=3.7pt}]
\def\filterthreshold{0.18}
\path[use as bounding box] (0,0) rectangle (339,126);
\node[heading] at (5,118) {\textbf{(a)}\enspace Polynomial response};
\node[heading] at (178,118) {\textbf{(b)}\enspace Action on singular components};

\begin{scope}[plot area=34]
  \fill[black!10] (0,0) rectangle (\filterthreshold,1.08);
  \draw[axis] (0,1.17) -- (0,1.24) -- (\filterthreshold,1.24) -- (\filterthreshold,1.17);
  \node[anchor=west] at ({\filterthreshold+.05},1.24) {No singular values};
  \node[anchor=west] at (.34,.92) {\(p(0)=1\)};
  \node at (.64,.26) {\(p(x)\approx 0\) for \(x\geq t\)};
\end{scope}
\node[input] at (216,100) {};
\node[anchor=west] at (223,100) {Input};
\node[selected] at (255,100) {};
\node[anchor=west] at (261,100) {Selected output};

\foreach \origin/\unit in {34/1,214/{1/2}} {
  \begin{scope}[plot area=\origin]
    \draw[black!48,densely dashed,line width=.5pt] (\filterthreshold,0) -- (\filterthreshold,1.08);
    \draw[axis] (-.06,1.08) -- (-.06,0) -- (1.045,0);
    \foreach \level/\labeltext in {0/0,1/\unit}
      \draw[axis] (-.06,\level) -- ++(-3pt,0) node[left=2.5pt] {\(\labeltext\)};
    \foreach \pos/\labeltext in {0/0,\filterthreshold/t,1/1}
      \draw[axis] (\pos,0) -- ++(0,-3pt) node[below=2.5pt] {\(\labeltext\)};
    \node at (.5,-.46) {\(x=\varsigma/\alpha\)};
  \end{scope}
}

\node[rotate=90] at (5,59.5) {\(p(x)\)};
\node[rotate=90] at (177,59.5) {Amplitude};
\begin{scope}[plot area=34]
  \draw[line width=1.1pt] plot[domain=0:1,samples=257] (\x,{kernelresponse(\x)});
\end{scope}
\foreach \pos [evaluate=\pos as \multiplier using kernelresponse(\pos)]
    in {0,0.33,0.66,1} {
  \begin{scope}[plot area=34]
    \node[selected] at (\pos,\multiplier) {};
  \end{scope}
  \begin{scope}[plot area=214]
    \ifdim\pos pt>0pt
      \draw[black!60,line width=.8pt,-{Stealth[length=3.8pt,width=4pt]},
        shorten >=4pt,shorten <=5pt] (\pos,1) -- (\pos,\multiplier);
    \fi
    \node[input] at (\pos,1) {};
    \node[selected] at (\pos,\multiplier) {};
  \end{scope}
}
\end{tikzpicture}}
\caption{Schematic of kernel filtering.
(a)~The response drops in the spectral gap.
(b)~The filter preserves the kernel component and suppresses the others}
\label{fig:kernel_filter}
\end{figure}

To construct an encoding of \(P_{\ker L}\), we want the selected
block to retain the input component in \(\ker L\) and suppress
its orthogonal complement. In a right singular basis, this means
assigning multiplier \(1\) to zero singular values and \(0\) to
nonzero ones. We approximate this response with a real even
polynomial \(p\), bounded in magnitude by \(1\) on
\([-1,1]\)~\citep{lin2020filtering,dalzell2024shortcut}.
If every nonzero singular value of \(L/\alpha\) is at least \(t\),
we choose \(p\) close to \(1\) at zero and to \(0\) on \([t,1]\);
the empty spectral gap \((0,t)\) allows the transition.
With exact input encoding and phases, QSVT applies the multiplier
\(p(\varsigma/\alpha)\) to each right singular component in the
selected block, without computing the singular basis. Other signal
outcomes contain the remaining weight.
In \cref{fig:kernel_filter}, the four right singular components have
equal input amplitudes, and the filter satisfies \(p(0)=1\).

For a local tolerance \(\varepsilon_{\mathrm{filt}}\in(0,1/2)\),
choose an even polynomial approximation to a rectangular window
with its positive transition between \(t/2\) and \(t\)~\citep[Lem.~29]{gilyen2019}.
Its degree is
\(d=O(t^{-1}\log(1/\varepsilon_{\mathrm{filt}}))\). Compute its phase angles
once before the measurement trials~\citep{haah2019}. The filter
alternates \(U_L\) and \(U_L^\dagger\) with phase rotations on the
selected input and output subspaces. A control qubit prepared in
\(|+\rangle=(|0\rangle+|1\rangle)/\sqrt2\) selects between the phase
sequence and its negative. Selecting \(|+\rangle\) on that qubit
gives the real polynomial response on the
input space~\citep[Cor.~18]{gilyen2019}. The resulting encoding of
\(P_{\ker L}\) has normalization \(1\) and uses \(O(d)\) encoding
calls and \(O(d)\) phase rotations. \Cref{lem_kernel_filter} in
\cref{app_kernel_filter_proof} bounds the error for finite-precision
encodings and rotations.

The two filters apply this circuit to different maps.
\Cref{tab:filter_applications} identifies each map, its normalized
threshold, and its target. The subsections below justify these
thresholds from the two supplied gap bounds.
\begin{table}[htbp]
\caption{Inputs and targets of the two filters. The constraint filter
supplies the projector used to construct \(T\). The Laplacian kernel
filter acts on \(T\) to select the persistent harmonic space}
\label{tab:filter_applications}
\centering
\renewcommand{\arraystretch}{1.15}
\begin{tabular}{@{}lllll@{}}
\toprule
Application & Map \(L\) & Normalization \(\alpha\) & Threshold \(t\) & Target \\
\midrule
Constraint filter & \(\pi_{Y\setminus X}\delta^q\) & \(\alpha_{\mathrm{up}}\) & \(\min\{1,\sqrt{\underline\gamma}/\alpha_{\mathrm{up}}\}\) & \(P_\Theta\) \\
Laplacian kernel filter & \(T\) & \(\alpha_T\) & \(\min\{1,\sqrt{\underline\lambda}/\alpha_T\}\) & \(P_\Delta\) \\
\bottomrule
\end{tabular}
\end{table}

The constraint map and \(T\) are extended by zero to padded
registers. Their kernel projectors, denoted \(P_{\Theta,\mathrm{pad}}\)
and \(P_{\Delta,\mathrm{pad}}\), agree with \(P_\Theta\) and \(P_\Delta\)
on the respective cochain spaces and act as the identity on padding.
The preparation in \cref{sec_state_preparation} produces an ideal
measured state supported on valid \(X\)-cochains, excluding this padding from
the measured trace.

\subsubsection{Encoding the codifferential}\label{sec_codifferential_block_encoding}\label{sec_coherent_block_restriction}

We construct a block encoding of the codifferential using local oracles
for simplex membership and restriction map entries.
The codifferential \(\delta^q\) is the adjoint of the coboundary \(d_Y^q\)
and maps \(C^{q+1}(Y;\mathcal F)\) to \(C^q(Y;\mathcal F)\).
For \(\sigma\in Y_q\) and \(\tau\in Y_{q+1}\), the coboundary block
and the corresponding codifferential block are
\[
 (d_Y^q)_{\tau,\sigma}=
 \begin{cases}
  [\sigma:\tau]\,\mathcal F_{\sigma\trianglelefteq\tau},
       & \sigma\text{ is a facet of }\tau,\\
  0, & \text{otherwise},
 \end{cases}
 \qquad
 (\delta^q)_{\sigma,\tau}=\bigl((d_Y^q)_{\tau,\sigma}\bigr)^\dagger.
\]
Thus a scalar row \((\sigma,j)\) of \(\delta^q\) indexes an output
coordinate and a column \((\tau,i)\) indexes an input coordinate.
Write \(\widehat\delta^q\) for its extension by zero to the common
padded register.

The sparse-access lemma~\citep[Lem.~48]{gilyen2019} expresses each
selected matrix entry as the inner product of a row state and a
column state. Its location oracles enumerate nonzero entries. Here the
ideal preparations start uniformly over fixed lists that may include zeros.
After checking the simplex degrees, we list the \(s_r\) candidate columns
of a row by inserting a missing vertex into \(\sigma\) and choosing \(i\).
We list the \(s_c\) candidate rows of a column by deleting a vertex
from \(\tau\) and choosing \(j\).

For a nonzero entry, the unique vertex in \(\tau\setminus\sigma\) and
the two stalk indices identify exactly one slot in each list with the
same row and column labels. In the matching column slot, the circuit
uses the binary entry returned by \(O_{\mathcal F}\) and the incidence
sign to set the \(|0\rangle\) amplitude of a signal qubit.
On this label with signal \(|0\rangle\),
the row amplitude is \(1/\sqrt{s_r}\) and the column amplitude is
\([\sigma:\tau]\overline{a_{ij}}/\sqrt{s_c}\), where \(a_{ij}\) is
the restriction entry divided by \(\zeta\) and hence satisfies
\(|a_{ij}|\le1\) (\cref{sec_local_input_access}).
Unlisted pairs have no shared label, and a listed pair contributes zero
if the restriction entry vanishes, a stalk index is padded, or
\(O_{q+1}^Y\) rejects the coface.

There are \(n-q-1\) possible insertions per row and \(q+2\) deletions
per column. Reserving \(d_{\max}\) stalk indices for each choice
fixes the list lengths at \(s_r=(n-q-1)d_{\max}\) and
\(s_c=(q+2)d_{\max}\), independent of the individual stalk dimensions.

The resulting unitary \(U_\delta\) therefore has ideal selected block
\(\widehat\delta^q/\alpha_{\mathrm{up}}\), with normalization factor
\(\alpha_{\mathrm{up}}=\zeta\sqrt{s_rs_c}
=\zeta\,d_{\max}\sqrt{(n-q-1)(q+2)}\).
We use the subscript \(\mathrm{up}\) because the up factor inherits
this normalization from the codifferential.
\Cref{prop_codifferential} gives the gate count and finite-precision error.

For \(q\ge1\), the same construction on \(X\) at degree \(q-1\)
encodes \((d_X^{q-1})^\dagger\) at scale \(\alpha_{\mathrm{down}}\).
Every nonzero row of \(\widehat\delta^q\) is indexed by a valid
coordinate over \(Y_q\), so \(O_q^X\) suffices to select the rows
inside or outside \(X_q\). The resulting unitaries encode the zero
extensions of \(\pi_q\delta^q\) and \(\pi_{Y\setminus X}\delta^q\),
respectively, with the same normalization factor \(\alpha_{\mathrm{up}}\)
(\cref{prop_block_restriction}).
The up factor uses the adjoint \(d_Y^q\pi_q^\dagger\) of the first
map and the kernel projector of the second.

\subsubsection{The constraint filter}\label{sec_the_theta_projector_no_pseudo_inverse_no_gram_square}

The constraint filter acts on \(U_L\), the encoding of
\(L=\pi_{Y\setminus X}\delta^q\) at normalization \(\alpha_{\mathrm{up}}\).
Since \(\ker L=\Theta\),
the filter targets \(P_\Theta\), the projector needed for the up factor.

By definition of the constraint gap, the smallest positive singular
value of \(\pi_{Y\setminus X}\delta^q\) is
\(\sqrt{\gamma_{\min}}\) when \(\pi_{Y\setminus X}\delta^q\ne0\).
The supplied bound \(\underline\gamma\) from (P3) therefore gives
a threshold for the nonzero singular values of the normalized map
\(\pi_{Y\setminus X}\delta^q/\alpha_{\mathrm{up}}\).
Using the scale \(\chi_\Theta\) defined after \cref{thm_main}, set
\begin{equation}\label{eq_inner_filter_scale}
 t_\Theta=\frac{1}{\chi_\Theta}.
\end{equation}
The unit floor in \(\chi_\Theta\) keeps \(t_\Theta\in(0,1]\)
also when \(\pi_{Y\setminus X}\delta^q=0\), in which case \(P_\Theta=I\).

At threshold \(t_\Theta\), the filter gives an approximate encoding
of \(P_{\Theta,\mathrm{pad}}\) with
normalization \(1\). With the precision schedule of
\cref{sec_error_budget}, its
polynomial degree is \(d_\Theta=\widetilde O(\chi_\Theta)\).
It uses \(O(d_\Theta)\) calls to \(U_L\) and \(U_L^\dagger\),
so its cost depends on the square root of the supplied constraint gap.

The image of \(d_Y^q\pi_q^{\dagger}\) lies in the valid cochain space,
so the padded projector acts there as \(P_\Theta\).
We can now compose their encodings to construct the up factor
\(P_\Theta d_Y^q\pi_q^{\dagger}\).

\subsubsection{Encoding the Laplacian factor}\label{sec_a_square_root_block_encoding_of_the_persistent_sheaf_laplacian}

We stack the encodings of the up and down factors in
\cref{eq_rectangular_factor} and retain a control qubit to distinguish
their output spaces.

For the up factor, first apply the encoding of \(d_Y^q\pi_q^{\dagger}\),
then apply the constraint filter's encoding of \(P_\Theta\) with separate
signal ancillas. This composition
gives an encoding of \(P_\Theta d_Y^q\pi_q^{\dagger}\) with
normalization \(1\cdot\alpha_{\mathrm{up}}=\alpha_{\mathrm{up}}\).
The projector therefore contributes no extra normalization factor.
The down encoding has normalization \(\alpha_{\mathrm{down}}\)
as defined after \cref{thm_main}.

To stack the encodings, choose control amplitudes proportional
to their normalizations, compensating for the scales of
their selected blocks.
Using \(\alpha_T\) from \cref{eq_factor_normalization}, prepare a
control qubit in
\(\alpha_T^{-1}(\alpha_{\mathrm{up}}|0\rangle+\alpha_{\mathrm{down}}|1\rangle)\)
and coherently apply the up encoding when the control is \(0\)
and the down encoding when it is \(1\). Both selected outputs
then have the common factor \(1/\alpha_T\). In the ideal selected
signal component, an input \(|\psi\rangle\) gives
\[
 \frac{1}{\alpha_T}\left(
 |0\rangle\,P_\Theta d_Y^q\pi_q^{\dagger}|\psi\rangle
 +|1\rangle\,(d_X^{q-1})^\dagger|\psi\rangle
 \right).
\]
Retaining the control qubit as an output block index therefore
produces \(T/\alpha_T\). The input embedding fixes this qubit to
\(|0\rangle\) before the branch preparation; the output embedding
retains both values and selects zero in all other signal ancillas.

These constructions give an approximate block-encoding \(U_T\)
of \(T\), with normalization \(\alpha_T\) and \(O(n+\log d_{\max})\)
signal ancillas. Throughout the allowed degree range,
\(\alpha_{\mathrm{down}}\le\sqrt2\,\alpha_{\mathrm{up}}\), so
\(\alpha_{\mathrm{up}}\le\alpha_T\le\sqrt3\,\alpha_{\mathrm{up}}\).

Each use of \(U_T\) invokes the constraint filter once, costing
\(O(d_\Theta)\) oracle calls, and uses \(O(1)\) further oracle calls
for the base map encodings. The total is \(O(1+d_\Theta)\),
including when the constraint filter is a known identity implemented
without queries. Each base-oracle call requires
\(\widetilde O(n^2)\) additional gates, with the reusable arithmetic
workspace specified in
\cref{app_resource_details}.

\subsubsection{The Laplacian kernel filter}\label{sec_kernel_projector}

The Laplacian kernel filter takes \(U_T\), the encoding of \(T\) at
normalization \(\alpha_T\), and targets \(P_\Delta=P_{\ker T}\) for the
measurement in \cref{eq_ideal_readout}.

Since \(T^\dagger T=\Delta_q^{X\hookrightarrow Y}\) by
\cref{eq_rectangular_gram}, the smallest positive singular value of
\(T\) is \(\sqrt{\lambda_{\min}}\) when \(T\ne0\).
The supplied lower bound \(\underline\lambda\) from (P4) gives
the threshold corresponding to the scale \(\chi_\Delta\) defined
after \cref{thm_main}:
\begin{equation}\label{eq_outer_filter_scale}
 t_\Delta=\frac{1}{\chi_\Delta}.
\end{equation}
The nonzero singular values of \(T/\alpha_T\) then lie in
\([t_\Delta,1]\). The unit floor in \(\chi_\Delta\) keeps \(t_\Delta\in(0,1]\) also when
\(T=0\), in which case \(P_\Delta=I\) on the valid input space.

At threshold \(t_\Delta\), the filter gives an approximate encoding
\(U_{P_\Delta}\) of \(P_{\Delta,\mathrm{pad}}\)
with normalization \(1\), completing Part~1 of
\cref{alg_normalized_betti}. With the precision schedule of
\cref{sec_error_budget}, its
polynomial degree is \(d_\Delta=\widetilde O(\chi_\Delta)\).

Each application of \(U_{P_\Delta}\) uses \(O(d_\Delta)\) calls to \(U_T\)
and \(U_T^\dagger\). Each such call costs \(O(1+d_\Theta)\) oracle
calls by
\cref{sec_a_square_root_block_encoding_of_the_persistent_sheaf_laplacian},
giving a total of
\[
 O(d_\Delta(1+d_\Theta))
 =\widetilde O(\chi_\Theta\chi_\Delta).
\]
The two factors come from resolving the singular-value thresholds
of the constraint map and \(T\), respectively. By the factorization
of \cref{lem_shorted,eq_rectangular_gram}, these thresholds involve
the square roots of the supplied constraint and persistent Laplacian gap bounds.
The floors in \(\chi_\Theta,\chi_\Delta\) retain the base-query cost
when either operator is zero.

\subsection{Estimating the acceptance probability}\label{sec_state_preparation}

Part~2 turns the encoding \(U_{P_\Delta}\) into an estimate of the
normalized dimension. The input must weight every valid cochain
coordinate equally, so its preparation is part of the estimation
procedure. We first construct this mixture, then describe the
measurement and repetition.

\subsubsection{Preparing the mixed input state}\label{sec_mixed_input_state}

Prepare the maximally mixed state \(\rho_q^X\)
on \(C^q(X;\mathcal F\vert_X)\) as the reduced half of a purification.
Start with a Dicke state over weight-\((q+1)\) simplex strings~\citep{bartschi2019} and
an independent uniform stalk label \(0\le j<R\). Fixed-point
amplitude amplification~\citep{yoder2014fixed} marks the joint predicate
``\(\sigma\in X_q\) and \(j<\dim\mathcal F(\sigma)\)'', using \(O_q^X\),
\(O_{\dim}\), and their uncomputation. The initial success probability is
exactly \(\xi_{q,\mathcal F}^{X}\) from \cref{eq_valid_density}, so the supplied bound
\(\underline\xi_{\mathcal F}\) schedules amplification. This prepares
an approximation to the uniform state on valid cochain coordinates,
\[
 |u_V\rangle=\frac{1}{\sqrt N}
 \sum_{\sigma\in X_q}\sum_{0\le j<\dim\mathcal F(\sigma)}|\sigma,j\rangle.
\]
This construction needs neither \(N\) nor individual simplex counts.

Copy the simplex and stalk basis labels into a fresh reference register \(E\)
with bitwise controlled-NOT (CNOT) gates. The joint state remains pure,
with reduced system state \(\rho_q^X\) in the ideal case. The reference
may be discarded for independent sampling and is retained for coherent
amplitude estimation.
The preparation cost is \(\widetilde O(\underline\xi_{\mathcal F}^{-1/2})\)
oracle calls; \cref{app_valid_preparation} gives its accuracy guarantee.

Using the pure state \(|u_V\rangle\) directly as the input would give
the ideal acceptance probability \(\langle u_V|P_\Delta|u_V\rangle\),
which generally differs from the normalized nullity. For example, let
\(X=Y\) be a connected graph on \(n\) vertices with the constant scalar
sheaf and the standard orthonormal basis in every stalk. At \(q=0\),
\(|u_V\rangle\) spans \(\ker\Delta_0\), so this probability is
\(1\), whereas the target is \(1/n\). With the reference register
retained, the ideal acceptance probability is the expectation of
\(P_\Delta\otimes I\) on the purification, equal to
\(\operatorname{tr}(P_\Delta\rho_q^{X})\).

\textbf{Padding and normalization.}
The preparation produces an ideal state supported on \(V\), so the identity
action of \(P_{\Delta,\mathrm{pad}}\) on padding contributes nothing to
the measured trace. \Cref{app_kernel_trace} proves the resulting
identity with the normalized Betti number.
Uniformity over cochain coordinates also matters when stalk dimensions vary.
Uniform sampling of simplices followed by uniform sampling inside each
nonzero stalk would instead weight a basis vector by the reciprocal of
its stalk dimension, and generally bias this trace. For example, stalk
dimensions \(1,2\) and a kernel supported on the first stalk give
\(1/2\) under that sampling rule instead of \(1/3\).

When every stalk has dimension \(d_{\max}\), so the supplied bound is tight,
the valid-basis density becomes
\(\xi_{q,\mathcal F}^{X}=(d_{\max}/R)\lvert X_q\rvert/\binom n{q+1}\).
Since \(d_{\max}/R\in(1/2,1]\), this recovers the simplex-density preparation
cost up to a constant factor.

\subsubsection{Measurement and estimation}\label{sec_measurement_estimation}

Let \(K\) be the retained signal block of the
final projector encoding, and let \(\widetilde\rho_q^X\) be the
prepared system state. Apply the encoding unitary with its
signal ancillas initialized to zero, and accept when all final signal
ancillas are measured as zero. The~acceptance~probability~is
\[
 p_{\mathrm{impl}}
 =\operatorname{tr}(K^\dagger K\widetilde\rho_q^X).
\]
In the ideal case, \(K=P_{\Delta,\mathrm{pad}}\) and
\(\widetilde\rho_q^X=\rho_q^X\), so the probability is exactly
\(p\) by \cref{eq_ideal_readout}. For independent sampling,
\cref{alg_normalized_betti} returns the mean of the acceptance bits.
For coherent amplitude estimation, retain the purification and use the
complete preparation and encoding circuit, its inverse, and a reflection
about the all-zero signal outcome. Take the median of independent runs
to reach the requested confidence. \Cref{app_measurement_error} bounds
the bias in \(p_{\mathrm{impl}}\) and proves both readout guarantees.

\section{Example and experiments}
\label{sec_triangle_example}

\begin{samepage}
Let \(X\) consist of the edges \(AB,AC\) and their vertices, and let
\(Y\) be the filled triangle \(ABC\).
Assign \((s,t)^{\mathsf T}\) to \(AB\), \((u,v)^{\mathsf T}\) to \(AC\),
and \(\xi\) to \(BC\).
We compute the persistent sheaf Betti number \(\beta_1^{X\hookrightarrow Y}\)
for the two choices of \(\mathcal F_{BC\trianglelefteq ABC}\) shown in
\cref{fig:triangle_setup}.

\setlength{\intextsep}{4pt}
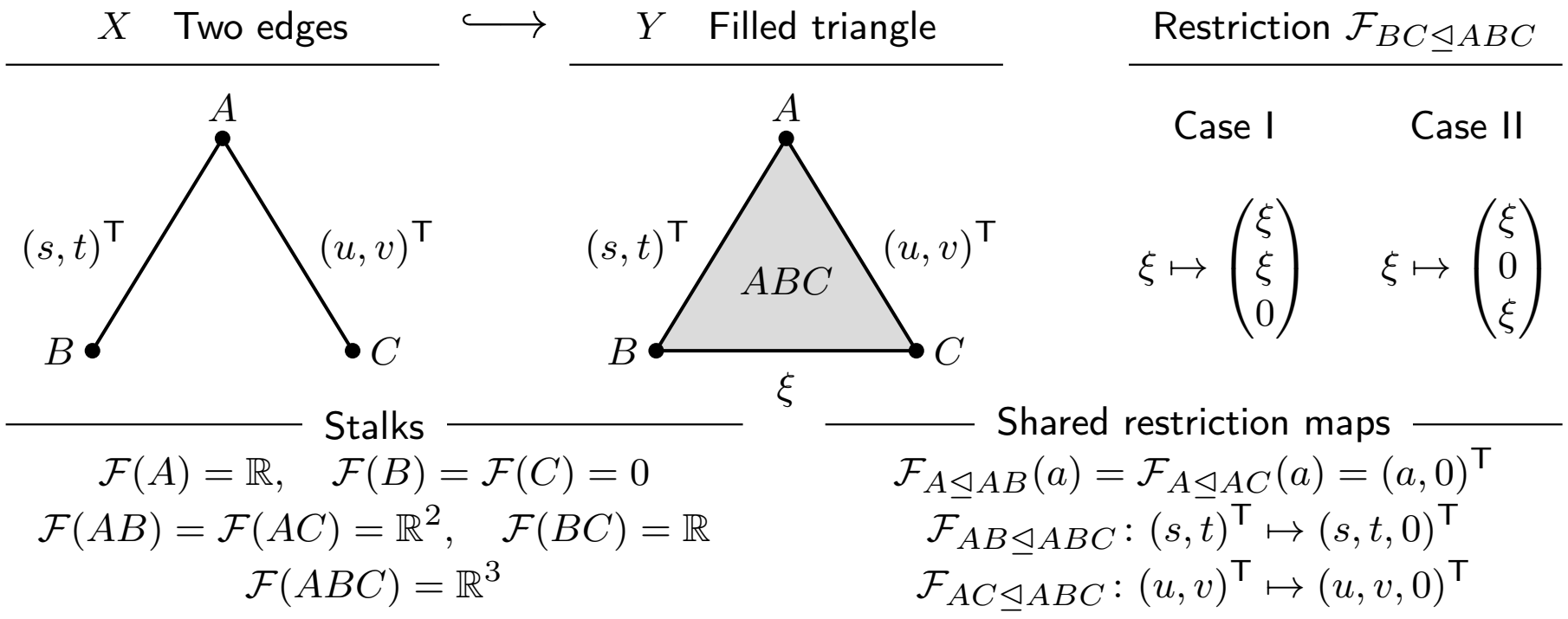
\begin{figure}[H]
\centering
\resizebox{\JournalFigureWidth}{!}{\begin{tikzpicture}[
  x=1pt,y=1pt,
  every node/.style={font=\small,inner sep=0pt,outer sep=0pt},
  heading/.style={font=\small\sffamily,anchor=base},
  vertex/.style={circle,fill=black,minimum size=3.6pt},
  edge/.style={line width=.8pt,line cap=round}]

\foreach \complex/\centerx in {X/49,Y/179} {
  \coordinate (\complex-A) at (\centerx,49);
  \coordinate (\complex-B) at (\centerx-30,0);
  \coordinate (\complex-C) at (\centerx+30,0);
}
\fill[black!14] (Y-A) -- (Y-B) -- (Y-C) -- cycle;
\draw[edge] (Y-B) -- node[below=5pt] {\(\xi\)} (Y-C);
\node at (179,16) {\(ABC\)};

\foreach \complex in {X,Y} {
  \draw[edge] (\complex-B) -- node[left=7pt] {\((s,t)^{\mathsf T}\)}
    (\complex-A) -- node[right=7pt] {\((u,v)^{\mathsf T}\)} (\complex-C);
  \foreach \point/\side in {A/above,B/left,C/right} {
    \node[vertex] at (\complex-\point) {};
    \node[\side=4pt] at (\complex-\point) {\(\point\)};
  }
}

\foreach \centerx in {49,179,308}
  \draw[line width=.45pt] (\centerx-50,66) -- (\centerx+50,66);
\node[heading] at (49,72) {\(X\)\quad Two edges};
\node[font=\large] at (114,75) {\(\lhook\joinrel\longrightarrow\)};
\node[heading] at (179,72) {\(Y\)\quad Filled triangle};
\node[heading] at (308,72) {Restriction \(\mathcal F_{BC\trianglelefteq ABC}\)};

\node[heading] at (280,49) {Case I};
\node[heading] at (336,49) {Case II};
\node at (280,19) {\(\xi\mapsto\begin{pmatrix}\xi\\\xi\\0\end{pmatrix}\)};
\node at (336,19) {\(\xi\mapsto\begin{pmatrix}\xi\\0\\\xi\end{pmatrix}\)};

\foreach \centerx/\titletext in {84/Stalks,273/Shared restriction maps}
  \draw[line width=.45pt] (\centerx-85,-17) -- (\centerx+85,-17)
    node[midway,fill=white,inner xsep=5pt,font=\small\sffamily] {\titletext};
\node[anchor=base] at (84,-31)
  {\(\mathcal F(A)=\mathbb R,\quad \mathcal F(B)=\mathcal F(C)=0\)};
\node[anchor=base] at (84,-44)
  {\(\mathcal F(AB)=\mathcal F(AC)=\mathbb R^2,\quad \mathcal F(BC)=\mathbb R\)};
\node[anchor=base] at (84,-57)
  {\(\mathcal F(ABC)=\mathbb R^3\)};
\node[anchor=base] at (273,-31)
  {\(\mathcal F_{A\trianglelefteq AB}(a)=\mathcal F_{A\trianglelefteq AC}(a)=(a,0)^{\mathsf T}\)};
\node[anchor=base] at (273,-44)
  {\(\mathcal F_{AB\trianglelefteq ABC}\colon (s,t)^{\mathsf T}\mapsto(s,t,0)^{\mathsf T}\)};
\node[anchor=base] at (273,-57)
  {\(\mathcal F_{AC\trianglelefteq ABC}\colon (u,v)^{\mathsf T}\mapsto(u,v,0)^{\mathsf T}\)};

\end{tikzpicture}}
\caption{The two sheaves have the same stalks and differ only in the restriction from \(BC\) to \(ABC\)}
\label{fig:triangle_setup}
\end{figure}
\end{samepage}

\subsection{Two sheaves on the same triangle}\label{sec_triangle_sheaves}

Order the vertices \(A<B<C\) and equip all stalks with Euclidean
inner products. In \cref{fig:triangle_setup}, both paths from \(A\)
to \(ABC\) send \(a\) to \((a,0,0)^{\mathsf T}\). Since the stalks
at \(B\) and \(C\) vanish, either choice of
\(\mathcal F_{BC\trianglelefteq ABC}\) is compatible with the remaining
restriction maps. Thus both choices define cellular sheaves.

The two sheaves agree on \(X\). In the edge order \(AB,AC\), a
cochain is \(x=(s,t,u,v)^{\mathsf T}\), so \(N=4\).
Since \(X\) contains no triangle, \(d_X^1=0\) and every \(x\) is a
cocycle. The coboundaries \(d_X^0a=(-a,0,-a,0)^{\mathsf T}\) form
a line, so \(\dim H^1(X;\mathcal F\vert_X)=3\).

To compute \(\beta_1^{X\hookrightarrow Y}\), we determine which classes
in this common cohomology space extend to \(Y\).

\subsection{Cocycle extension and the persistent kernel}\label{sec_triangle_extension}

Every cochain extension of \(x\) to \(Y\) has the form
\(z=\pi_1^\dagger x+w=(s,t,u,v,\xi)^{\mathsf T}\), where
\mbox{\(w=(0,0,0,0,\xi)^{\mathsf T}\in\ker\pi_1\)}.

Write \(b=\mathcal F_{BC\trianglelefteq ABC}(1)\).
Then \(b_{\mathrm I}=(1,1,0)^{\mathsf T}\) in~Case~I and
\(b_{\mathrm{II}}=(1,0,1)^{\mathsf T}\) in~Case~II.
The signs on \(AB,AC,BC\) are \(+,-,+\), giving
\begin{equation}\label{eq_triangle_face}
 d_Y^1 z=d_Y^1(\pi_1^\dagger x+w)
 =\underbrace{(s-u,t-v,0)^{\mathsf T}}_{d_Y^1\pi_1^\dagger x}
  +\underbrace{\xi b}_{d_Y^1w}.
\end{equation}
The extension is a cocycle exactly when this vector vanishes.
Adding \(d_X^0a\) to \(x\) leaves both differences unchanged, so
solvability depends only on \([x]\).

For example, take \(x_0=(1,1,-1,-1)^{\mathsf T}\). The first term in
\eqref{eq_triangle_face} is then \((2,2,0)^{\mathsf T}=2b_{\mathrm I}\).
In Case I, \(\xi=-2\) cancels it. In Case II, the second coordinate
stays equal to \(2\) for every \(\xi\). The squared norm of the
coboundary is then \((2+\xi)^2+4+\xi^2=2(\xi+1)^2+6\).
The minimum occurs at \(\xi=-1\), leaving the residual
\((1,2,-1)^{\mathsf T}\) orthogonal to \(b_{\mathrm{II}}\).

For arbitrary \(x\), the minimizing value
\(\xi=-b^{\mathsf T}d_Y^1\pi_1^\dagger x/2\) cancels the component of
\(d_Y^1\pi_1^\dagger x\) along \(b\), as in \cref{fig:projector_geometry}(a).
The constraint map is
\(\pi_{Y\setminus X}\delta^1=b^{\mathsf T}\), so
\cref{eq_constraint_kernel} gives \(\Theta=b^\perp\) and
\(P_\Theta=I_3-bb^{\mathsf T}/2\). The orthogonal residual
\(P_\Theta d_Y^1\pi_1^\dagger x\) is the up factor applied to \(x\).
Since the relative coboundaries are precisely the multiples of \(b\),
this residual represents the obstruction to extension in
\(H^2(Y,X;\mathcal F)=\mathbb R^3/\operatorname{span}\{b\}\).

Both restrictions \(\xi\mapsto\xi b\) have rank one and operator norm
\(\sqrt2\). In \cref{eq_triangle_face}, the first term ranges over the
plane \(\mathbb R^2\times\{0\}\) as \(x\) varies, and the second ranges
over the line \(\operatorname{span}\{b\}\) as \(\xi\) varies.
In Case I the line lies in the plane, so \(x\) extends to a cocycle exactly when
\(s-u=t-v\). In Case II the line meets the plane only at zero.
The third coordinate forces \(\xi=0\), so \(x\) extends exactly when
\(s=u\) and \(t=v\). The image of the plane in the relative quotient
therefore has dimension one in Case I and two in Case II.

The down factor vanishes on cochains orthogonal to the coboundaries,
as in \cref{fig:projector_geometry}(b). Here \((d_X^0)^\dagger x=-(s+u)\).
Adding \(d_X^0a\) changes \(s+u\) by \(-2a\), so each class has
exactly one representative with \(s+u=0\). In particular, \(x_0\)
is already the harmonic representative of its class on \(X\).

\begin{samepage}
To compute \(\beta_1^{X\hookrightarrow Y}\), we seek the harmonic cochains
on \(X\) that extend to cocycles on \(Y\). By~\eqref{eq_rectangular_factor},
these are precisely the cochains for which the following sum~of~squares~vanishes.
\begin{equation}\label{eq_triangle_energy}
 \begin{aligned}
 \|Tx\|^2
 &=(s+u)^2+\min_{w\in\ker\pi_1}\|d_Y^1(\pi_1^\dagger x+w)\|^2\\
 &=(s+u)^2+
 \begin{cases}
 \big((s-u-t+v)/\sqrt2\big)^2 & \text{in Case I},\\
 \big((s-u)/\sqrt2\big)^2+(t-v)^2 & \text{in Case II}.
 \end{cases}
 \end{aligned}
\end{equation}
\end{samepage}
Setting \(u=-s\) in the extension conditions gives \(t-v=2s\)
in Case I and \(s=0,\ t=v\) in Case II. With
\(h=(0,1,0,1)^{\mathsf T}/\sqrt2\), we obtain
\begin{equation}\label{eq_triangle_kernels}
 \ker T_{\mathrm I}=\operatorname{span}\{h,x_0/2\},\qquad
 \ker T_{\mathrm{II}}=\operatorname{span}\{h\}.
\end{equation}
Thus \([x_0]\in\operatorname{im}\pi^\bullet\) only in Case I, and
\(\beta_1^{X\hookrightarrow Y}=\dim\ker T\) falls from \(2\) to \(1\).

\subsection{From the persistent kernel to the measurement probability}
\label{sec_triangle_measurement}

In both cases \cref{alg_normalized_betti} uses the maximally mixed state
\(\rho_1^X=I_4/4\). By \cref{eq_ideal_readout,eq_triangle_kernels}, the
ideal acceptance probability \(p=\beta_1^{X\hookrightarrow Y}/4\) is
\(1/2\) in Case I and \(1/4\) in Case II.

The shared direction \(h\) contributes equally to both probabilities.
In Case I the kernel also contains \(x_0/2\), a unit vector orthogonal
to \(h\). Hence
\begin{equation}\label{eq_triangle_difference}
 P_{\Delta,\mathrm I}-P_{\Delta,\mathrm{II}}=\frac{x_0x_0^{\mathsf T}}4,
 \qquad
 p_{\mathrm I}-p_{\mathrm{II}}
 =\operatorname{tr}\!\left(\frac{x_0x_0^{\mathsf T}}4\,\rho_1^X\right)
 =\frac14.
\end{equation}
The mixed input thus reveals the loss of \([x_0]\) without preparing \(x_0/2\).

Both cases admit \(d_{\max}=3\) and \(\zeta=2\), with \(R=4\) and
valid-basis density \(4/(3\cdot4)=1/3\). In each sum of squares in
\cref{eq_triangle_energy} the coefficient vectors are orthogonal.
Their squared norms give the positive eigenvalues of \(T^\dagger T\),
namely \(2,2\) in Case I and \(1,2,2\) in Case II. Since
\(\|b\|^2=2\), the two filters in \cref{tab:filter_applications} can
use \(\underline\gamma=2\) and \(\underline\lambda=1\) in both cases.

If \(\lvert\widehat p-p\rvert<1/8\), rounding \(4\widehat p\) to the
nearest integer recovers \(\beta_1^{X\hookrightarrow Y}\). For this
pair, \(\widehat p\) then exceeds the midpoint \(3/8\) exactly when
\([x_0]\) extends to \(Y\). With \(\varepsilon<1/8\), \cref{thm_main}
guarantees this accuracy with probability at least \(1-\eta\) per case.

\subsection{Seven-qubit implementation and hardware results}
\label{sec_triangle_experiment}

When \([x_0]\) ceases to extend, \cref{eq_triangle_difference} predicts a
drop of \(1/4\) in the acceptance probability. To test this prediction
within our hardware budget, we specialize \cref{alg_normalized_betti} to
the triangle. We encode the maps directly and use the spectra computed in
\cref{sec_triangle_measurement} to shorten both filters. Before compilation,
the circuits differ only in the gates encoding the restriction from \(BC\)
to \(ABC\).

Two system qubits label the edge and the stalk coordinate, with
\(00,01,10,11\) corresponding to \(s,t,u,v\). All four labels are valid,
so two Bell pairs with reference qubits prepare \(\rho_1^X=I_4/4\)
without the amplitude amplification of \cref{sec_mixed_input_state}.
The other three qubits are signal ancillas.

With the bounds in \cref{sec_triangle_measurement}, \cref{eq_factor_normalization}
gives \(\alpha_T=\sqrt{252}\) for the general construction from local oracles.
Encoding the maps directly reduces this normalization factor to \(\sqrt2\).
A Hadamard gate on the edge qubit forms the sum and difference of the edge
vectors, each scaled by \(1/\sqrt2\). The first ancilla flags the
unused sum component \(t+v\), and a sign change gives \(-(s+u)/\sqrt2\)
for the down factor. The second ancilla flags the component of
\((s-u,t-v,0)^{\mathsf T}/\sqrt2\) along \(b\). Selecting zero on this
ancilla applies \(P_\Theta\) for the up factor. The block selected by
zero on both ancillas is \(T/\sqrt2\).

The general filters in \cref{tab:filter_applications} use gap bounds and
must suppress entire intervals. Here the only positive singular value
of \(b^{\mathsf T}/\sqrt2\) is \(1\), so the quadratic response \(1-z^2\)
on singular values \(z\) realizes \(P_\Theta\). The possible positive
singular values of \(T/\sqrt2\) are \(1/\sqrt2\) and \(1\). The quartic
kernel filter \((1-z^2)(1-2z^2)\) vanishes at both and equals one at zero.
It uses two calls each to the encoding of \(T\) and its inverse. The third
ancilla combines two QSVT sequences with opposite phases.

The same polynomials work in both cases without knowledge of the
multiplicities or a basis of \(\ker T\). With exact gates, selecting \(000\)
gives \(K=P_\Delta\) and hence the ideal acceptance probability
\(p_{\mathrm{impl}}=\operatorname{tr}(K^\dagger K)/4
=\beta_1^{X\hookrightarrow Y}/4=p\).

We built both circuits in Qiskit~\citep{qiskit2024} and ran them in a
single batch on IonQ Forte Enterprise~1 with debiasing
disabled~\citep{ionqDebiasing}. The depths and two-qubit gate counts in
\cref{tab:triangle_counts} come from the compiler's native gate
sequences~\citep{ionqNativeGates}. We used \(m=2952\) shots per circuit,
as prescribed by \cref{alg_normalized_betti} for \(\varepsilon=\eta=0.05\).
The estimate \(\widehat p\) is the fraction of all shots in which the three
signal ancillas read \(000\), regardless of the system and reference bits.

The observed frequencies were \(0.4228\) in Case~I and \(0.2368\) in
Case~II. The difference
\(\widehat p_{\mathrm I}-\widehat p_{\mathrm{II}}\approx 0.1860\)
was smaller than the \(1/4\) predicted for the loss of \([x_0]\).
Rounding \(4\widehat p\) recovers the persistent sheaf Betti numbers
\(2\) and \(1\), respectively (\cref{fig:triangle_readout}).

\begingroup
\setlength{\intextsep}{10pt}
\begin{figure}[H]
\centering
\resizebox{\JournalFigureWidth}{!}{\begin{tikzpicture}[
  x=502pt,y=1pt,
  every node/.style={inner sep=0pt,outer sep=0pt,font=\small},
  labeltext/.style={font=\fontsize{8.5bp}{10bp}\selectfont\sffamily,anchor=east},
  guide/.style={line width=.45pt,draw=black!35}]

\fill[black!8] (1/8,58) rectangle (5/8,72);
\node[labeltext] at (.103,65) {Rounded \(4\widehat p\)};
\foreach \rank in {1,2}
  \node at ({\rank/4},65) {\(\rank\)};
\draw[black!55,line width=.45pt] (3/8,58) -- (3/8,72);

\foreach \caseid/\idealy/\rank/\estimate/\low/\high in {
  I/48/2/0.42276423/0.40485854/0.44082319,
  II/22/1/0.23678862/0.22155078/0.25254985} {
  \pgfmathsetmacro{\hardwarey}{\idealy-11}
  \node[anchor=west,font=\small\sffamily] at (-.052,{(\idealy+\hardwarey)/2}) {Case \caseid};
  \node[labeltext] at (.103,\idealy) {Ideal};
  \node[labeltext] at (.103,\hardwarey) {Hardware};
  \draw[guide] (1/8,\idealy) -- (5/8,\idealy);
  \draw[guide] (1/8,\hardwarey) -- (5/8,\hardwarey);
  \draw[line width=1.5pt] ({\rank/4},{\idealy-4.5}) -- ({\rank/4},{\idealy+4.5});
  \draw[line width=.85pt] (\low,\hardwarey) -- (\high,\hardwarey);
  \foreach \endpoint in {\low,\high}
    \draw[line width=.65pt] (\endpoint,{\hardwarey-3}) -- (\endpoint,{\hardwarey+3});
  \fill (\estimate,\hardwarey) circle[radius=2.3pt];
}

\draw[black!75,line width=.7pt,dash pattern=on 2.5pt off 2pt]
  (3/8,58) -- (3/8,0);
\draw[line width=.5pt] (1/8,0) -- (5/8,0);
\node[labeltext] at (.103,-9) {Acceptance probability};
\foreach \pos/\ticktext in {.125/{1/8},.25/{1/4},.375/{3/8},.5/{1/2},.625/{5/8}} {
  \draw[line width=.5pt] (\pos,0) -- (\pos,-2.5);
  \node[anchor=base] at (\pos,-12) {\(\ticktext\)};
}
\end{tikzpicture}}
\caption{Vertical ticks mark ideal probabilities. Dots show measured
frequencies with \(95\%\) confidence intervals. The dashed line at \(3/8\)
separates the two rounding intervals}
\label{fig:triangle_readout}
\end{figure}
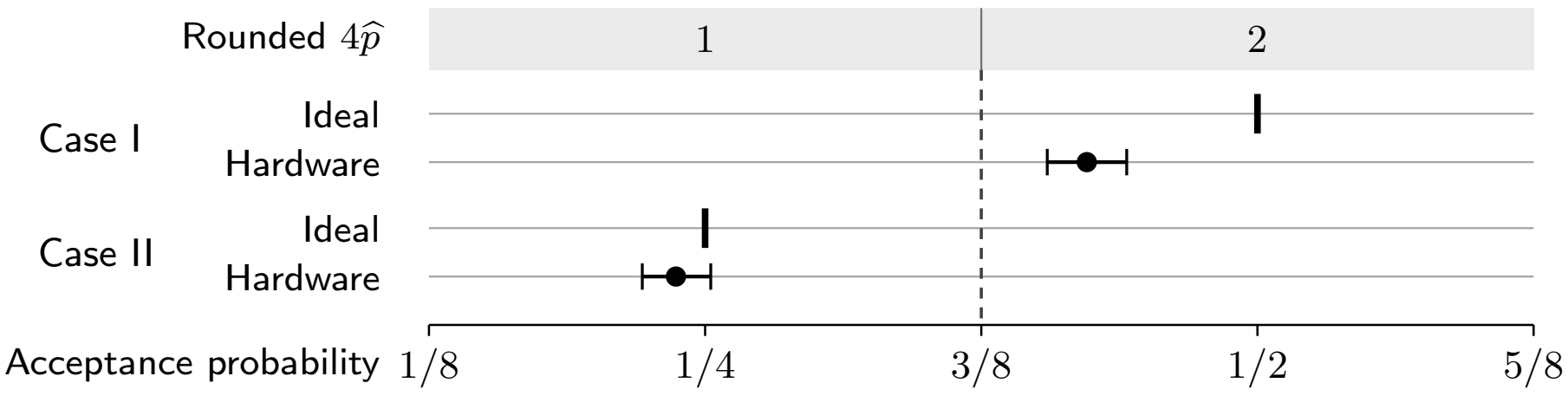

\begin{table}[!htbp]
\caption{Results on IonQ Forte Enterprise~1 with \(95\%\) confidence
intervals (CIs). Depth counts layers of disjoint native gates before
measurement. All two-qubit gates are \(ZZ\) rotations}
\label{tab:triangle_counts}
\centering
\setlength{\tabcolsep}{2.8pt}
\renewcommand{\arraystretch}{1.15}
\begin{tabular}{@{}lccccccccc@{}}
\toprule
& \multicolumn{2}{c}{Theory}
& \multicolumn{2}{c}{Compiled circuit}
& \multicolumn{5}{c}{Hardware measurements}\\
\cmidrule(lr){2-3}\cmidrule(lr){4-5}\cmidrule(l){6-10}
Case & \(\beta_1^{X\hookrightarrow Y}\) & \(p\)
 & Depth & \(ZZ\) gates & Accepted/total & \(\widehat p\) & \(95\%\) CI
 & \(\lvert\widehat p-p\rvert\) & \(4\widehat p\)\\
\midrule
I  & \(2\) & \(1/2\) & 89 & 37 & \(1248/2952\) & 0.4228
   & \([0.4049,0.4408]\) & 0.0772 & 1.6911 \\
II & \(1\) & \(1/4\) & 93 & 37 & \(699/2952\) & 0.2368
   & \([0.2216,0.2525]\) & 0.0132 & 0.9472 \\
\bottomrule
\end{tabular}
\end{table}
\endgroup

For each circuit we computed an exact \(95\%\) Clopper--Pearson interval
for the device acceptance probability by inverting the two binomial tails
at \(0.025\) each~\citep{clopper1934binomial}.
The intervals quantify sampling uncertainty within this batch,
assuming independent shots with a fixed probability per circuit.
The intervals lie on opposite sides of \(3/8\), each entirely within
the range that rounds to the correct integer.
In Case~I, however, even the upper limit \(0.4408\) is below
\(1/2-0.05=0.45\). The absolute errors were \(0.0772\) and \(0.0132\),
so only Case~II met the probability tolerance \(\varepsilon=0.05\).
Additional hardware noise falls outside the error budget of \cref{thm_main}.

\section{Discussion}\label{sec_discussion}

We have given a quantum algorithm for estimating normalized persistent
sheaf Betti numbers from local sheaf data. \Cref{thm_main} provides
guarantees from the input oracles to the final estimate, including
the preparation needed when stalk dimensions vary and errors
propagated through both filters.

In the triangle experiment, rounding recovered both persistent sheaf
Betti numbers even though the error in Case~I exceeded the prescribed
tolerance. In general, adjacent counts at fixed \(N\) give probabilities
\(1/N\) apart. Rounding \(N\widehat p\) recovers the count whenever
\(\lvert\widehat p-p\rvert<1/(2N)\). A constant additive error guarantee
cannot distinguish an exponentially small \(p\) from zero, and recovering
the count can require correspondingly more queries~\citep{berry2024}.
The supplied density, dimension, norm, and gap bounds determine the
cost of reaching the requested accuracy.

A further computational question is how to obtain these bounds
efficiently. In particular, the algorithm assumes valid lower bounds on
the two spectral gaps without verifying them. Overestimating either gap
can introduce systematic bias that repeated sampling cannot remove.
A full resource analysis must therefore account for the cost of deriving
or certifying these bounds. For structured restriction maps, tighter
encoding normalizations could further reduce the query cost.
Comparisons with classical algorithms under the same input model would
help assess the practical value of the construction.

\backmatter

\bmhead*{Acknowledgments.}
The authors used OpenAI Codex to assist with language editing,
code development, and data analysis.

\edef\mainfigurecount{\arabic{figure}}
\edef\maintablecount{\arabic{table}}
\begin{appendices}
\setcounter{figure}{\mainfigurecount}
\setcounter{table}{\maintablecount}
\renewcommand{\thefigure}{\arabic{figure}}
\renewcommand{\thetable}{\arabic{table}}
\renewcommand{\theHequation}{appendix.\thesection.\arabic{equation}}

\section{Block encodings from oracles}\label{app_oracle_implementation}

This appendix bounds the precision and workspace of the codifferential
encoding of \cref{sec_codifferential_block_encoding} and
justifies row selection on its padded register.

\subsection{Precision and workspace of the codifferential encoding}\label{app_codifferential_encoding}

\begin{proposition}\label{prop_codifferential}
For \(b\ge\lceil\log_2(2+n d_{\max})\rceil\), let
\(w=n+\lceil\log_2 d_{\max}\rceil\).
The codifferential has an
\((\alpha_{\mathrm{up}},w+3,\varepsilon_\delta)\)-block-encoding
\(U_\delta\), where
\(\alpha_{\mathrm{up}}=\zeta\,d_{\max}\sqrt{(n-q-1)(q+2)}\) and
\(\varepsilon_\delta\le\sqrt{2}\,\alpha_{\mathrm{up}}2^{-b}
+\varepsilon_{\mathrm{synth}}\).
Here \(\varepsilon_{\mathrm{synth}}\) bounds the absolute error from
circuit synthesis. The encoding uses \(O(1)\) calls to \(O_{q+1}^Y\)
and \(O_{\mathcal F}\). At the working precision of \cref{sec_error_budget}
it uses \(\widetilde O(n^2)\) additional gates. Its adjoint encodes
\(d_Y^q\) with the same parameters.
\end{proposition}

\textbf{Binary restriction values.}
For a truncated complex value, \(\mathrm{Enc}_b\) concatenates the
encodings of its real and imaginary parts. Each has a sign bit
(\(1\) for negative), one integer bit and \(b\) fractional bits,
with zero encoded by all zeros. The query uses \(2(b+2)\) value qubits,
\begin{equation}\label{eq_restriction_value_oracle}
 O_{\mathcal F}|\sigma,\tau,i,j\rangle|z\rangle
 =|\sigma,\tau,i,j\rangle
  |z\mathbin{\oplus}\mathrm{Enc}_b(\widetilde a_{ij})\rangle,
\end{equation}
where \(\oplus\) is bitwise XOR and \(\widetilde a_{ij}\) is the
truncated scaled entry of \cref{sec_local_input_access}.

\textbf{Entry truncation.}
The selected amplitude within a column slot uses
\(\widetilde c=[\sigma:\tau]\overline{\widetilde a_{ij}}\) in place of
\(c=[\sigma:\tau]\overline{a_{ij}}\). Truncating each component toward
zero gives \(|\widetilde c|\le |c|\le1\) and
\(|\widetilde c-c|\le\sqrt{2}\,2^{-b}\), with zeros preserved exactly.
After multiplying the selected block by \(\alpha_{\mathrm{up}}\),
the resulting error matrix \(E\) has entries of magnitude at most
\(\sqrt{2}\,\zeta\,2^{-b}\), with at most \(s_r\) per row and
\(s_c\) per column that can be nonzero. Hence
\(\|E\|\le\sqrt{\|E\|_\infty\|E\|_1}
\le\sqrt{2}\,\alpha_{\mathrm{up}}2^{-b}\).

\textbf{Candidate enumeration and synthesis.}
A reversible scan of the \(n\) vertex bits finds the occupied or
unoccupied position of a specified rank. The vertex where the two
simplex labels differ recovers the rank and hence, together with the
stalk index, the slot. These scans take \(O(n\log n)\) gates using
a binary counter, and arithmetic on the slot indices takes
\(\operatorname{poly}(b)\) gates. The column preparation checks
\(O_{q+1}^Y\) before reading the restriction entry. Computing and
clearing both answers costs \(O(1)\) queries.

A second \(w\)-qubit label, separate row and column flags, and one signal
qubit account for the \(w+3\) block ancillas. For the truncated matrix
in units of \(\zeta\), choose absolute synthesis error
\(\epsilon_{\mathrm{sparse}}=\sqrt{s_rs_c}\,2^{-b}\).
Since \(\sqrt{s_rs_c}\le n d_{\max}\), we have
\(\log_2(s_rs_c/\epsilon_{\mathrm{sparse}})=b+\log_2\sqrt{s_rs_c}=O(b)\).
At this precision the sparse-access construction, including the rotation
with selected amplitude \(\widetilde c\), uses \(O(w+b^{5/2})\) one-
and two-qubit gates beyond the list circuits and oracle calls and
\(O(b^{5/2})\) temporary qubits, which are
uncomputed~\citep[Lem.~48]{gilyen2019}. In the original units the
synthesis error is at most \(\zeta\epsilon_{\mathrm{sparse}}
=\alpha_{\mathrm{up}}2^{-b}\). At the logarithmic precision of
\cref{sec_error_budget}, the scans, arithmetic and synthesis together
give the stated \(\widetilde O(n^2)\) gate bound.

\subsection{Coordinate selection and membership access}\label{app_membership_access}

Let \(\Pi_X\) denote the orthogonal projector onto the valid subspace
\(V\) of \cref{sec_valid_coordinates}. It extends
\(\pi_q^\dagger\pi_q\) by zero to the padded register.

The membership oracle acts on a vertex-subset bit string and a flag as
\[
 O_q^X|\sigma\rangle|a\rangle
 =|\sigma\rangle|a\oplus f_X(\sigma)\rangle,
\]
where \(f_X(\sigma)=1\) exactly when \(\sigma\in X_q\).
The oracle \(O_{q+1}^Y\) similarly marks \(Y_{q+1}\).

\begin{proposition}\label{prop_block_restriction}
Compute \(O_q^X\) into a fresh zero ancilla and apply a NOT gate.
The zero-ancilla block is the simplex selector
\(Q_X|\sigma,j\rangle=f_X(\sigma)|\sigma,j\rangle\);
omitting the NOT gives \(I-Q_X\). Each uses one membership query.
The selector \(Q_X\) retains all \(R\) stalk indices over each
\(\sigma\in X_q\). Thus \(Q_X=\Pi_X\) exactly when
\(\dim\mathcal F(\sigma)=R\) for every \(\sigma\in X_q\).
In all cases, writing hats for zero-extended operators,
\[
 Q_X\widehat\delta^q=\widehat{\pi_q\delta^q},\qquad
 (I-Q_X)\widehat\delta^q=\widehat{\pi_{Y\setminus X}\delta^q}.
\]
Indeed, every nonzero row of \(\widehat\delta^q\) is a valid stalk
coordinate over a simplex of \(Y_q\). Composing the selectors with
\(U_\delta\) and \(U_\delta^\dagger\), using separate signal ancillas,
therefore yields encodings with normalization factor \(\alpha_{\mathrm{up}}\) of
\(d_Y^q\pi_q^\dagger\), \(d_Y^q\pi_{Y\setminus X}^\dagger\),
and their adjoints, each with error at most \(\varepsilon_\delta\).
No dimension query or additional
membership oracle is needed for these products.
\end{proposition}

By closure under faces, every coface accepted by \(O_{q+1}^Y\) has
all its facets in \(Y_q\). Hence \(O_q^X\) alone distinguishes the
nonzero rows inside \(X_q\) from those outside it. At degree \(q-1\)
on \(X\), the same argument uses \(O_q^X\) to certify the cofaces,
so \(O_q^X\) and \(O_{\mathcal F}\) also suffice for the down factor.

\section{Proof of Theorem~\ref{thm_main}}\label{app_main_proof}

This appendix details the error and resource analysis for
\cref{alg_normalized_betti}.
Throughout, \(V\) is the valid cochain subspace of
\cref{sec_valid_coordinates}, with
\(N=\sum_{\sigma\in X_q}\dim\mathcal F(\sigma)>0\), and
\(\rho_q^X=I_V/N\), extended by zero on \(V^\perp\).
It suffices to consider \(0<\varepsilon<1\), since the constant
output zero has error at most one.

\subsection{Accuracy of the mixed input state}\label{app_valid_preparation}

By \cref{eq_valid_density}, the initial state of \cref{sec_mixed_input_state}
has squared overlap \(\xi_{q,\mathcal F}^X\) with \(V\) and normalized
projection \(|u_V\rangle\). Given (P1), fixed-point
amplitude amplification~\citep[Thm.~27]{gilyen2019} prepares
\(|\widetilde u_V\rangle\) with
\(\bigl\||\widetilde u_V\rangle-|u_V\rangle\bigr\|\le\varepsilon_{\mathrm{sign}}\)
using \(O(\underline\xi_{\mathcal F}^{-1/2}
\log(1/\varepsilon_{\mathrm{sign}}))\) calls to \(O_q^X\) and \(O_{\dim}\),
including uncomputation. The error includes circuit synthesis.

Copying the basis labels from the system \(S\) to the reference \(E\) preserves
this error bound and maps the ideal state to
\[
 |\Psi\rangle=\frac{1}{\sqrt N}
 \sum_{\sigma\in X_q}\sum_{0\le j<\dim\mathcal F(\sigma)}
 |\sigma,j\rangle_S|\sigma,j\rangle_E,
 \qquad
 \operatorname{tr}_E|\Psi\rangle\langle\Psi|=\rho_q^X.
\]
The ideal and prepared joint density operators differ by at most
\(2\varepsilon_{\mathrm{sign}}\) in trace norm. Contractivity under partial trace gives
\(\|\widetilde\rho_q^X-\rho_q^X\|_1\le2\varepsilon_{\mathrm{sign}}\).

\subsection{Effect of padding on the kernel measurement}\label{app_kernel_trace}

By \cref{eq_rectangular_gram}, \(P_\Delta\) projects onto \(\ker T\) in \(V\).
The simplex selector and the zero entries at invalid stalk indices make
\(T_{\mathrm{pad}}\) vanish on \(V^\perp\). Thus
\[
 \ker T_{\mathrm{pad}}=\ker T\oplus V^\perp,
 \qquad
 P_{\Delta,\mathrm{pad}}=P_\Delta\oplus I_{V^\perp}.
\]
Since \(\rho_q^X\) is supported on \(V\), \cref{eq_ideal_readout} gives
\(\operatorname{tr}(P_{\Delta,\mathrm{pad}}\rho_q^X)
=\operatorname{tr}(P_\Delta\rho_q^X)=p\).

\subsection{Nested approximation errors}\label{sec_error_budget}

We now specify the precisions used by the construction in
\cref{sec_quantum_subroutines}. The symbols
\(\varepsilon_\delta,\varepsilon_\Theta,\varepsilon_T,\varepsilon_\Delta\)
bound the absolute operator-norm errors of the encodings of
\(\delta^q,P_{\Theta,\mathrm{pad}},T,P_{\Delta,\mathrm{pad}}\),
respectively.

\subsubsection{Accuracy of the kernel filter}\label{app_kernel_filter_proof}

\begin{lemma}[Kernel projection from an approximate block encoding]
\label{lem_kernel_filter}
Let \(L\) be a linear map between finite-dimensional input and
output spaces, whose dimensions need not agree. Let \(U_L\) be
an \((\alpha,a,\varepsilon_L)\)-block-encoding of \(L\), with
\(\alpha>0\) and \(\|L\|\le\alpha\). Suppose every nonzero
singular value of \(L/\alpha\) lies in \([t,1]\), where
\(t\in(0,1]\), and coherently controlled phase rotations on the
selected input and output subspaces are available. For every
\(\varepsilon_{\mathrm{filt}}\in(0,1/2)\), a real even polynomial,
bounded in magnitude by \(1\) on \([-1,1]\), gives a QSVT encoding
of \(P_{\ker L}\) with normalization \(1\) and error satisfying
\[
 \begin{aligned}
 d&=O\!\left(t^{-1}\log(1/\varepsilon_{\mathrm{filt}})\right),\\
 \varepsilon_{\mathrm{ker}}
 &\le\varepsilon_{\mathrm{filt}}
       +C d\sqrt{\varepsilon_L/\alpha},
 \end{aligned}
\]
where \(d\) is the polynomial degree and \(C=4\) suffices.
The circuit uses \(O(d)\) calls to \(U_L,U_L^\dagger\) and
\(O(d)\) selected-subspace phase rotations. The local budget
\(\varepsilon_{\mathrm{filt}}\) includes polynomial approximation
and phase synthesis. The target projector acts on the full input
space, including all right null directions.
\end{lemma}

\begin{proof}[Proof of \cref{lem_kernel_filter}]
Apply the rectangle approximation~\citep[Lem.~29]{gilyen2019}
with center \(3t/4\), transition half-width \(t/4\), and error
\(\varepsilon_{\mathrm{filt}}/2\). It gives a real even polynomial
\(p\) of degree \(O(t^{-1}\log(1/\varepsilon_{\mathrm{filt}}))\),
bounded in magnitude by \(1\) on \([-1,1]\), such that
\[
 |p(x)-1|\le\varepsilon_{\mathrm{filt}}/2
 \quad (|x|\le t/2),\qquad
 |p(x)|\le\varepsilon_{\mathrm{filt}}/2
 \quad (t\le|x|\le1).
\]
Retain a full orthonormal basis of right singular vectors of
\(L\), assigning singular value zero to any extra input
directions. By the gap promise, each normalized singular value
is either zero or at least \(t\). Thus the even singular-value
transform satisfies
\[
 \bigl\|p^{(\mathrm{SV})}(L/\alpha)-P_{\ker L}\bigr\|
 \le\varepsilon_{\mathrm{filt}}/2.
\]
This includes rectangular right null directions and padding. If
\(L=0\), the target is the identity on the entire input space.

Real-polynomial QSVT~\citep[Cor.~18]{gilyen2019} realizes this
transform as a selected block with normalization \(1\), using
\(O(d)\) calls to the input unitary and its inverse and
\(O(d)\) controlled phase rotations. To account for the actual
input encoding, put
\(\widetilde L=\alpha J_{\mathrm{out}}^\dagger U_LJ_{\mathrm{in}}\).
Both \(L/\alpha\) and \(\widetilde L/\alpha\) are contractions,
and their difference has norm at most \(\varepsilon_L/\alpha\).
Apply the perturbation bound~\citep[Lem.~22]{gilyen2019} to the two conjugate QSVT
polynomials whose average realizes the real response in
Corollary~18. Averaging preserves its perturbation bound, giving
\[
 \bigl\|p^{(\mathrm{SV})}(\widetilde L/\alpha)
       -p^{(\mathrm{SV})}(L/\alpha)\bigr\|
 \le4d\sqrt{\varepsilon_L/\alpha}.
\]
No gap promise on \(\widetilde L\) is needed.

Synthesize the phase rotations so that the sum of their
operator-norm errors is at most \(\varepsilon_{\mathrm{filt}}/2\).
A telescoping comparison of the unitary products gives the same
bound on the selected-block error. Adding the polynomial,
input-encoding, and synthesis contributions proves the lemma,
with \(C=4\).
\end{proof}

\subsubsection{Error propagation through the construction}

Use the same precision \(b\ge\lceil\log_2(2+n d_{\max})\rceil\) for
all base encodings. For a base map with normalization \(\alpha\),
\cref{app_codifferential_encoding} bounds the truncation error by
\(\sqrt{2}\,\alpha 2^{-b}\) and the synthesis error by \(\alpha 2^{-b}\).
Thus \(e=(1+\sqrt{2})2^{-b}\) bounds the normalized error of each map.
We take \(\varepsilon_\delta=\alpha_{\mathrm{up}}e\) for \(\delta^q\).
For \(q\ge1\), the corresponding bound for the down factor is
\(\alpha_{\mathrm{down}}e\).

Adjoint encodings preserve the absolute error bound.
For products, encodings of \(L_1,L_2\) with parameters
\((\alpha_i,a_i,\varepsilon_i)\) and
\(\|L_i\|\le\alpha_i\), for \(i=1,2\), give error at most
\(\alpha_1\varepsilon_2+\alpha_2\varepsilon_1\)~\citep[Lem.~53]{gilyen2019}.
Since the selectors in \cref{prop_block_restriction} are exact and
have normalization \(1\), the constraint-map encoding has normalized
error at most \(e\).

With local filtering budget \(\varepsilon_{\mathrm{rect},\Theta}\)
and threshold \(t_\Theta\), \cref{lem_kernel_filter} gives an encoding of
\(P_{\Theta,\mathrm{pad}}\), with normalization \(1\) and
\begin{equation}\label{eq_inner_filter_bounds}
 \begin{aligned}
 d_\Theta&=O\!\left(\chi_\Theta
       \log(1/\varepsilon_{\mathrm{rect},\Theta})\right),\\
 \varepsilon_\Theta&\le\varepsilon_{\mathrm{rect},\Theta}
       +4d_\Theta\sqrt e.
 \end{aligned}
\end{equation}

In the stack of
\cref{sec_a_square_root_block_encoding_of_the_persistent_sheaf_laplacian},
the two base errors occupy orthogonal output spaces. Their combined
norm is at most
\(\sqrt{(\alpha_{\mathrm{up}}e)^2+(\alpha_{\mathrm{down}}e)^2}
=\alpha_T e\).
The product rule adds at most \(\alpha_{\mathrm{up}}\varepsilon_\Theta\)
for the constraint filter. Synthesizing the control rotation to
operator-norm error at most \(e\) adds at most \(\alpha_T e\)
after rescaling. Hence
\begin{equation}\label{eq_factor_encoding_bounds}
 \varepsilon_T\le\alpha_{\mathrm{up}}\varepsilon_\Theta+2\alpha_T e,
 \qquad
 \frac{\varepsilon_T}{\alpha_T}\le\varepsilon_\Theta+2e.
\end{equation}
The normalized bound uses \(\alpha_T\ge\alpha_{\mathrm{up}}\)
and also holds at \(q=0\), when only the up factor is present.

For the Laplacian kernel filter, let \(\varepsilon_{\mathrm{rect}}\) be
the local filtering budget. Applying \cref{lem_kernel_filter}
to the \(T\)-encoding at threshold \(t_\Delta\) gives a
\((1,\cdot,\varepsilon_\Delta)\)-block-encoding of
\(P_{\Delta,\mathrm{pad}}\), where
\begin{equation}\label{eq_outer_filter_bounds}
 \begin{aligned}
 d_\Delta&=O\!\left(\chi_\Delta\log(1/\varepsilon_{\mathrm{rect}})\right),\\
 \varepsilon_\Delta
 &\le\varepsilon_{\mathrm{rect}}
   +4d_\Delta\sqrt{\varepsilon_T/\alpha_T}\\
 &\le\varepsilon_{\mathrm{rect}}
   +4d_\Delta\sqrt{\varepsilon_\Theta+2e}.
 \end{aligned}
\end{equation}
The final expression follows from \cref{eq_factor_encoding_bounds}.
Each query by the Laplacian kernel filter uses the complete factor
encoding, so the projector circuit costs \(O(d_\Delta(1+d_\Theta))\)
base-oracle calls.

\subsubsection{Choosing the precision}

We choose the precisions from the outer filter inward to ensure
\(\varepsilon_\Delta\le\varepsilon/8\).
Set \(\varepsilon_{\mathrm{rect}}=\varepsilon/16\) and choose
\(d_\Delta\) using \cref{eq_outer_filter_bounds}. Next set
\(\varepsilon_{\mathrm{rect},\Theta}
=(\varepsilon_{\mathrm{rect}}/(8d_\Delta))^2\)
and choose \(d_\Theta\) using \cref{eq_inner_filter_bounds}.
Use degree bounds of at least one in these formulas, even when a
known identity filter needs no queries. Finally, choose \(b\) large
enough that \(e\le(\varepsilon_{\mathrm{rect},\Theta}/(4d_\Theta))^2\).

Then \cref{eq_inner_filter_bounds} gives
\(\varepsilon_\Theta\le2\varepsilon_{\mathrm{rect},\Theta}\).
Since \(e\le\varepsilon_{\mathrm{rect},\Theta}\),
\cref{eq_factor_encoding_bounds} gives
\(\varepsilon_T/\alpha_T\le4\varepsilon_{\mathrm{rect},\Theta}\).
Substituting in \cref{eq_outer_filter_bounds} yields
\[
 \varepsilon_\Delta
 \le\varepsilon_{\mathrm{rect}}
    +8d_\Delta\sqrt{\varepsilon_{\mathrm{rect},\Theta}}
 =2\varepsilon_{\mathrm{rect}}=\varepsilon/8.
\]
The required upper bound on \(e\) scales as
\(\varepsilon_{\mathrm{rect}}^4/(d_\Delta^4d_\Theta^2)\)
because each filter takes a square root of its input error bound.
Taking
\(b=\Theta(\log(n d_{\max} d_\Delta d_\Theta/\varepsilon_{\mathrm{rect}}))\)
with a sufficiently large constant satisfies both this bound and
\(b\ge\lceil\log_2(2+n d_{\max})\rceil\).
The tighter budget for the constraint filter increases \(d_\Theta\) only logarithmically,
since
\(\log(1/\varepsilon_{\mathrm{rect},\Theta})
=O(\log(d_\Delta/\varepsilon_{\mathrm{rect}}))\).
Thus \(d_\Theta=\widetilde O(\chi_\Theta)\) and
\(d_\Delta=\widetilde O(\chi_\Delta)\).

\subsection{Measurement bias and estimation}\label{app_measurement_error}

By \cref{app_valid_preparation}, the prepared state satisfies
\(\|\widetilde\rho_q^X-\rho_q^X\|_1
\le2\varepsilon_{\mathrm{sign}}\).
Let \(K\) be the selected block of \(U_{P_\Delta}\), so
\(\|K-P_{\Delta,\mathrm{pad}}\|\le\varepsilon_\Delta\).
It is a contraction because it is a block of a unitary. Thus
\[
 \begin{aligned}
 \|K^\dagger K-P_{\Delta,\mathrm{pad}}\|
 &=\|K^\dagger(K-P_{\Delta,\mathrm{pad}})
             +(K^\dagger-P_{\Delta,\mathrm{pad}})P_{\Delta,\mathrm{pad}}\|\\
 &\le2\varepsilon_\Delta.
 \end{aligned}
\]
Measurement of all signal ancillas as zero has probability
\(p_{\mathrm{impl}}
=\operatorname{tr}(K^\dagger K\widetilde\rho_q^X)\).
Using the ideal trace identity from \cref{app_kernel_trace} and
\(\|K^\dagger K\|\le1\), we obtain
\[
 \begin{aligned}
 |p_{\mathrm{impl}}-p|
 &\le
 \left|\operatorname{tr}\!\left(
 K^\dagger K(\widetilde\rho_q^X-\rho_q^X)\right)\right|
 +\left|\operatorname{tr}\!\left(
 (K^\dagger K-P_{\Delta,\mathrm{pad}})\rho_q^X\right)\right|\\
 &\le2\varepsilon_{\mathrm{sign}}+2\varepsilon_\Delta.
 \end{aligned}
\]
Choose \(\varepsilon_{\mathrm{sign}}\le\varepsilon/8\).
Together with \(\varepsilon_\Delta\le\varepsilon/8\) from
\cref{sec_error_budget}, this bounds the preparation and projector
contributions by \(\varepsilon/4\) each, for a total bias of at most
\(\varepsilon/2\).

Reserve the remaining \(\varepsilon/2\) for estimating
\(p_{\mathrm{impl}}\). For \(0<\eta<1\), averaging
\(m\ge\lceil2\varepsilon^{-2}\log(2/\eta)\rceil\) independent
outcomes gives
\(\lvert\widehat p-p_{\mathrm{impl}}\rvert\le\varepsilon/2\)
with probability at least \(1-\eta\), by the
Chernoff--Hoeffding bound~\citep{hoeffding1963inequalities}. On this event,
\[
 \lvert\widehat p-p\rvert
 \le 2\varepsilon_{\mathrm{sign}}+2\varepsilon_\Delta
      +\varepsilon/2
 \le \varepsilon.
\]
These allocations are upper bounds on contributions to the final
error; the actual errors need not exhaust them. The local filtering
budgets are already contained in \(\varepsilon_\Delta\) and are not
added again.
For coherent amplitude estimation, retain the purification and use
the complete compiled preparation and encoding circuit, its
inverse, and the reflection about the accepting signal outcome.
The amplitude-estimation bound~\citep[Thm.~12]{brassard2002} is
\[
 |\widehat p-p_{\mathrm{impl}}|
 \le \frac{2\pi\sqrt{p_{\mathrm{impl}}(1-p_{\mathrm{impl}})}}{m_{\mathrm{AE}}}
       +\frac{\pi^2}{m_{\mathrm{AE}}^2}
\]
with probability at least \(8/\pi^2\), using \(O(m_{\mathrm{AE}})\) coherent
applications. Choose \(m_{\mathrm{AE}}\) as the least power of two with
\(m_{\mathrm{AE}}\ge4\pi/\varepsilon\). Then \(m_{\mathrm{AE}}=O(\varepsilon^{-1})\)
and the bound is at most \(\varepsilon/2\). A median over
\(O(\log(2/\eta))\) independent runs raises confidence to
\(1-\eta\), for a total of
\(O(\varepsilon^{-1}\log(2/\eta))\) applications.
These applications estimate the same fixed \(p_{\mathrm{impl}}\);
the systematic bias remains bounded by \(\varepsilon/2\).
The synthesis allowance below preserves a per-run success
probability greater than \(1/2\).

\subsection{Query costs, workspace, and circuit synthesis}\label{app_resource_details}

\textbf{Oracle queries.}
Each of the \(O(d_\Delta)\) calls to \(U_T\) or \(U_T^\dagger\) costs
\(O(1+d_\Theta)\) base queries by \cref{sec_error_budget}. The constant
term covers the base maps even when the constraint filter is the identity.
For a zero map, the gap of one assigned in \cref{sec_promises} can exceed
the squared normalization factor. Taking both \(\chi_\Theta\) and
\(\chi_\Delta\) to be at least one retains the base cost in this case.

Including preparation (\cref{app_valid_preparation}), one use of the
circuit or its inverse costs
\(\widetilde O(\underline\xi_{\mathcal F}^{-1/2}+\chi_\Theta\chi_\Delta)\)
queries. The repetition counts in \cref{app_measurement_error} then give
the totals in \cref{tab:complexity}.

\begin{table}[!htbp]
\caption{Resources for \cref{thm_main}, including state preparation and
both filters. Gate and qubit counts exclude the internal implementation
of the supplied oracles}
\label{tab:complexity}
\centering
\begin{tabular}{@{}ll@{}}
\toprule
Quantity & Scaling\\
\midrule
Qubits & \(O(n+\log^{5/2}(2+n/\varepsilon))\)\\
State preparation & \(\widetilde O((q+1)n\underline\xi_{\mathcal F}^{-1/2})\) additional gates and \(\widetilde O(\underline\xi_{\mathcal F}^{-1/2})\) oracle calls\\
Degree for \(P_\Theta\) & \(d_\Theta=\widetilde O(\chi_\Theta)\)
  (\cref{eq_inner_filter_bounds})\\
Degree for \(P_\Delta\) & \(d_\Delta=\widetilde O(\chi_\Delta)\)
  (\cref{eq_outer_filter_bounds})\\
Apply \(U_{P_\Delta}\) & \(O(d_\Delta(1+d_\Theta))=\widetilde O(\chi_\Theta\chi_\Delta)\) base-oracle calls\\
Independent trials & \(O(\varepsilon^{-2}\log(2/\eta))\)\\
Coherent applications & \(O(\varepsilon^{-1}\log(2/\eta))\)\\
Total queries (sampling) & \(\widetilde O(\varepsilon^{-2}[\underline\xi_{\mathcal F}^{-1/2}+\chi_\Theta\chi_\Delta])\)\\
Total queries (coherent) & \(\widetilde O(\varepsilon^{-1}[\underline\xi_{\mathcal F}^{-1/2}+\chi_\Theta\chi_\Delta])\)\\
\bottomrule
\end{tabular}
\end{table}

\textbf{Additional gates.}
Each amplification step uses \(O((q+1)n)\) gates for a constant number
of applications of the Dicke state circuit and its inverse with ideal
rotations~\citep{bartschi2019}. Preparing and checking stalk labels and
applying reflections cost \(O(n+\log d_{\max})\) gates per step, as does
the final copy to the reference. The preparation bound follows from
\cref{app_valid_preparation} and (P2). For the projector, \cref{prop_codifferential} gives
\(\widetilde O(n^2)\) additional gates per base-oracle call.

\textbf{Workspace.}
The system, reference, index registers, flags, and reflections together
use \(O(n+\log d_{\max})\) qubits. The \(O(b^{5/2})\) arithmetic qubits
of \cref{app_codifferential_encoding} are reused at each call.
Coherent estimation adds \(O(\log(1/\varepsilon))\) qubits.
Under (P1)--(P4), \(b=O(\log(n/\varepsilon))\), giving the stated
bound and hence \(O(n)\) qubits for inverse-polynomial target error.

\textbf{Phase computation and synthesis.}
For each degree-\(d\) filter, computing the phases once before the trials
takes \(O(d^3\operatorname{polylog}(d/\varepsilon_{\mathrm{filt}}))\)
classical time~\citep{haah2019} and no oracle calls. Under (P1)--(P4)
this cost and the additional gates per trial are polynomial for
inverse-polynomial target error.

Split \(\varepsilon_{\mathrm{filt}}\) equally between polynomial
approximation and phase synthesis. For \(L=O(d)\) rotations with \(L>0\),
an operator-norm error of at most \(\varepsilon_{\mathrm{filt}}/(2L)\)
per rotation suffices by telescoping the product of unitaries.
Use the base precision of \cref{sec_error_budget} for the base and control
rotations, and split \(\varepsilon_{\mathrm{sign}}\) equally between
amplification error and synthesis of the preparation circuit.

For coherent estimation, allow total operator error at most \(1/16\)
per run for the additional rotations. This changes any event probability
by at most \(1/8\), leaving success probability at least
\(8/\pi^2-1/8>1/2\) by \cref{app_measurement_error}. Taking the median
of \(O(\log(2/\eta))\) runs therefore still gives confidence \(1-\eta\).
This completes the proof of \cref{thm_main}.

\section{Proof of the shorted-operator identity}\label{app_shorted_proof}

We use the block definitions of \cref{lem_shorted}.

\begin{proof}
By \cref{eq_persistent_coboundary}, \(d_{X\hookrightarrow Y}^q x\)
is \(P_\Theta d_Y^q\pi_q^{\dagger}x\) viewed in \(\Theta\).
Applying the constrained codifferential to this vector gives
\begin{equation}\label{eq_up_projector}
 \Delta_{q,\mathrm{up}}^{X\hookrightarrow Y}
 =\pi_q(d_Y^q)^\dagger P_\Theta d_Y^q\pi_q^{\dagger}.
\end{equation}
Since \(P_\Theta^\dagger P_\Theta=P_\Theta\), this also equals
\((P_\Theta d_Y^q\pi_q^{\dagger})^\dagger(P_\Theta d_Y^q\pi_q^{\dagger})\).

To obtain the Schur-complement form, observe that
the orthogonal projector onto \(\operatorname{im}(d_Y^q\pi_{Y\setminus X}^{\dagger})\)
is \(d_Y^q\pi_{Y\setminus X}^{\dagger}D^+\pi_{Y\setminus X}(d_Y^q)^{\dagger}\). By
\cref{eq_constraint_kernel},
\(P_\Theta=I-d_Y^q\pi_{Y\setminus X}^{\dagger}D^+\pi_{Y\setminus X}(d_Y^q)^{\dagger}\).
Substituting into the displayed expression and using the definitions of
\(A\) and \(B\) gives
\[
\begin{aligned}
 \Delta_{q,\mathrm{up}}^{X\hookrightarrow Y}
 &=\pi_q(d_Y^q)^\dagger P_\Theta d_Y^q\pi_q^{\dagger}\\
 &=A-BD^+\pi_{Y\setminus X}(d_Y^q)^\dagger d_Y^q\pi_q^{\dagger}\\
 &=A-BD^+B^\dagger.
\end{aligned}
\]
The required range inclusion follows from
\[
\begin{aligned}
 \operatorname{im}B^\dagger
 &\subseteq\operatorname{im}\big(\pi_{Y\setminus X}(d_Y^q)^\dagger\big)\\
 &=\operatorname{im}\big(\pi_{Y\setminus X}(d_Y^q)^\dagger
                        d_Y^q\pi_{Y\setminus X}^{\dagger}\big)
  =\operatorname{im}D.
\end{aligned}
\]
\end{proof}

\section{Comparison with existing constructions}\label{sec_resource_comparison}

\Cref{tab:related_algorithms} compares the resource dependencies of
this algorithm and two scalar constructions discussed in
\cref{sec_related_work}, for additive error \(\varepsilon\) in the
normalized invariant at fixed confidence.
It separates query counts from the cost of implementing the input
oracles. In the scalar columns, \(\xi_q^X=|X_q|/\binom n{q+1}\).
For the direct mapping~\citep{mcardle2026}, let
\(\varsigma_*>0\) be the smaller nonzero singular-value gap of
\(\partial_q^X\) and \(\partial_{q+1}^Y\), and let \(g_*>0\) bound
the distance below one of the nonunit singular values of the product
of its kernel and image projectors. Let \(C_H,C_M,C_S\) denote
the costs of one prepared projector use for the persistent Laplacian
construction~\citep{hayakawa2022}, the direct mapping~\citep{mcardle2026},
and this work, respectively. Then
\begin{align*}
 C_H&=\widetilde O\!\left((\xi_q^X)^{-1/2}
                +\frac{q^4n^6}{\gamma_{\min}^2\lambda_{\min}}\right),\quad q\ge1,\\
 C_M&=\widetilde O\!\left((\xi_q^X)^{-1/2}
                +\frac{\sqrt n}{\varsigma_*\sqrt{g_*}}\right),\\
 C_S&=\widetilde O\!\left(\underline\xi_{\mathcal F}^{-1/2}
                +\chi_\Theta\chi_\Delta\right).
\end{align*}
The first expression is the membership-query
bound~\citep[Thm.~8]{hayakawa2022}. The second follows from the boundary,
intersection-projector, and preparation
costs~\citep[Tables~5--6 and App.~D.1]{mcardle2026}. Its rank-estimation
primitive estimates \(\sqrt p\); error \(\varepsilon/3\) in that
amplitude suffices for error \(\varepsilon\) in \(p\), for
\(0<\varepsilon<1\). Thus its normalized task does not require
recovering the raw simplex count. The parameters \(\varsigma_*,g_*\)
concern different operators from those defining our constraint and
persistent Laplacian gaps; we do not establish a conversion between them.
The formulas also use different encoding scales and exclude oracle
implementation costs, so they do not order the algorithms on an
arbitrary instance.

\begin{table}[!htbp]
\caption{Quantum persistence constructions at a common normalized
additive accuracy. The text defines \(C_H,C_M,C_S\). Implementing the
supplied oracles incurs an additional gate cost}
\label{tab:related_algorithms}
\centering
\setlength{\tabcolsep}{3pt}
\begin{tabular}{@{}
 >{\raggedright\arraybackslash}p{.14\linewidth}
 >{\raggedright\arraybackslash}p{.25\linewidth}
 >{\raggedright\arraybackslash}p{.27\linewidth}
 >{\raggedright\arraybackslash}p{.27\linewidth}@{}}
\toprule
 & \citep{hayakawa2022} & \citep{mcardle2026}, direct mapping & This work\\
\midrule
Target & \(\beta_q^{X\hookrightarrow Y}/|X_q|\), scalar coefficients
 & Same scalar target & \(\beta_q^{X\hookrightarrow Y}/N\), sheaf coefficients\\[3pt]
Input & Simplex membership & Simplex membership and boundary circuits
 & Membership, dimensions, restriction entries\\[3pt]
Encoding scales & Boundary \(O(n(q+1))\); projector \(1\)
 & Boundary \(\sqrt n\); persistent projector \(2\)
 & \(\alpha_{\mathrm{up}},\alpha_T\); projector \(1\)\\[3pt]
Gap promises & Eliminated Gram block and persistent Laplacian
 & Boundary singular values and gap \(g_*\) of the projector product
 & Supplied \(\underline\gamma,\underline\lambda\) for the sheaf operators\\[3pt]
Input density & \(\xi_q^X\) & \(\xi_q^X\)
 & \(\xi_{q,\mathcal F}^X=N/(R\binom n{q+1})\)\\[3pt]
Total queries & \(\widetilde O(\varepsilon^{-2}C_H)\), sampling
 & \(\widetilde O(\varepsilon^{-1}C_M)\), coherent estimation
 & \(\widetilde O(\varepsilon^{-1}C_S)\) coherent;
 \(\widetilde O(\varepsilon^{-2}C_S)\) sampling\\
\bottomrule
\end{tabular}
\end{table}

\end{appendices}

\begingroup
\interlinepenalty=10000
\bibliography{references}

\begin{thebibliography}{57}
\providecommand{\natexlab}[1]{#1}
\providecommand{\url}[1]{{#1}}
\providecommand{\urlprefix}{URL }
\providecommand{\doi}[1]{\url{https://doi.org/#1}}
\providecommand{\eprint}[2][]{\url{#2}}
 \bibcommenthead

\bibitem[{Akhalwaya et~al.(2024)Akhalwaya, Ubaru, Clarkson, Squillante,
  Jejjala, He, Naidoo, Kalantzis, and Horesh}]{akhalwaya2024noisy}
Akhalwaya IY, Ubaru S, Clarkson KL, et~al (2024) Topological data analysis on
  noisy quantum computers. In: The Twelfth International Conference on Learning
  Representations (ICLR 2024), pp 34945--34978,
  {\href{https://arxiv.org/abs/2209.09371}{{arXiv:2209.09371}}}

\bibitem[{Akhalwaya et~al.(2025)Akhalwaya, Bhayat, Connolly, Herbert, Horesh,
  Sorci, and Ubaru}]{akhalwaya2025montecarlo}
Akhalwaya IY, Bhayat A, Connolly A, et~al (2025) Comparing quantum and
  classical {Monte Carlo} algorithms for estimating {Betti} numbers of clique
  complexes. Quantum 9:1901. \doi{10.22331/q-2025-10-31-1901}

\bibitem[{Ameneyro et~al.(2024)Ameneyro, Maroulas, and Siopsis}]{ameneyro2024}
Ameneyro B, Maroulas V, Siopsis G (2024) Quantum persistent homology. Journal
  of Applied and Computational Topology 8:1961--1980.
  \doi{10.1007/s41468-023-00160-7}, arXiv:2202.12965

\bibitem[{Anderson and Trapp(1975)}]{anderson1975}
Anderson WNJr., Trapp GE (1975) Shorted operators {II}. SIAM Journal on Applied
  Mathematics 28:60--71. \doi{10.1137/0128007}

\bibitem[{Apers et~al.(2023)Apers, Gribling, Sen, and Szab{\'o}}]{apers2023}
Apers S, Gribling S, Sen S, et~al (2023) A (simple) classical algorithm for
  estimating {Betti} numbers. Quantum 7:1202. \doi{10.22331/q-2023-12-06-1202},
  arXiv:2211.09618

\bibitem[{B{\"a}rtschi and Eidenbenz(2019)}]{bartschi2019}
B{\"a}rtschi A, Eidenbenz S (2019) Deterministic preparation of {Dicke} states.
  In: 22nd International Symposium on Fundamentals of Computation Theory (FCT
  2019), pp 126--139, \doi{10.1007/978-3-030-25027-0_9}, arXiv:1904.07358

\bibitem[{Basu and Cox(2024)}]{basu2024harmonic}
Basu S, Cox N (2024) Harmonic persistent homology. SIAM Journal on Applied
  Algebra and Geometry 8(1):189--224. \doi{10.1137/22M1518761}

\bibitem[{Berry et~al.(2024)Berry, Su, Gyurik, King, Basso, Barba, Rajput,
  Wiebe, Dunjko, and Babbush}]{berry2024}
Berry DW, Su Y, Gyurik C, et~al (2024) Analyzing prospects for quantum
  advantage in topological data analysis. PRX Quantum 5:010319.
  \doi{10.1103/PRXQuantum.5.010319}, arXiv:2209.13581

\bibitem[{Black et~al.(2023)Black, Maxwell, and Nayyeri}]{black2023}
Black M, Maxwell W, Nayyeri A (2023) An incremental span-program-based
  algorithm and the fine print of quantum topological data analysis.
  \doi{10.48550/arXiv.2307.07073}, arXiv:2307.07073,
  {\href{https://arxiv.org/abs/2307.07073}{{arXiv:2307.07073}}}

\bibitem[{Brassard et~al.(2002)Brassard, H{\o}yer, Mosca, and
  Tapp}]{brassard2002}
Brassard G, H{\o}yer P, Mosca M, et~al (2002) Quantum amplitude amplification
  and estimation. In: Lomonaco SJJr., Brandt HE (eds) Quantum Computation and
  Information, Contemporary Mathematics, vol 305. American Mathematical
  Society, p 53--74, \doi{10.1090/conm/305/05215}, arXiv:quant-ph/0005055

\bibitem[{Clopper and Pearson(1934)}]{clopper1934binomial}
Clopper CJ, Pearson ES (1934) The use of confidence or fiducial limits
  illustrated in the case of the binomial. Biometrika 26(4):404--413.
  \doi{10.1093/biomet/26.4.404}

\bibitem[{Curry et~al.(2016)Curry, Ghrist, and Nanda}]{curry2016morse}
Curry J, Ghrist R, Nanda V (2016) Discrete {Morse} theory for computing
  cellular sheaf cohomology. Foundations of Computational Mathematics
  16(4):875--897. \doi{10.1007/s10208-015-9266-8}

\bibitem[{Curry(2014)}]{curry2014sheaves}
Curry JM (2014) Sheaves, cosheaves and applications. PhD thesis, University of
  Pennsylvania, {\href{https://arxiv.org/abs/1303.3255}{{arXiv:1303.3255}}}

\bibitem[{Dalzell(2024)}]{dalzell2024shortcut}
Dalzell AM (2024) A shortcut to an optimal quantum linear system solver.
  {\href{https://arxiv.org/abs/2406.12086}{{arXiv:2406.12086}}}

\bibitem[{Dey et~al.(2024)Dey, Russold, and Samaga}]{dey2024complexes}
Dey TK, Russold F, Samaga SN (2024) Efficient algorithms for complexes of
  persistence modules with applications. In: 40th International Symposium on
  Computational Geometry (SoCG 2024), Leibniz International Proceedings in
  Informatics (LIPIcs), vol 293. Schloss Dagstuhl -- Leibniz-Zentrum f{\"u}r
  Informatik, pp 51:1--51:18, \doi{10.4230/LIPIcs.SoCG.2024.51},
  {\href{https://arxiv.org/abs/2403.10958}{{arXiv:2403.10958}}}

\bibitem[{Edelsbrunner et~al.(2002)Edelsbrunner, Letscher, and
  Zomorodian}]{edelsbrunner2002persistence}
Edelsbrunner H, Letscher D, Zomorodian A (2002) Topological persistence and
  simplification. Discrete \& Computational Geometry 28(4):511--533.
  \doi{10.1007/s00454-002-2885-2}

\bibitem[{Gharibian and Le~Gall(2023)}]{gharibian2023}
Gharibian S, Le~Gall F (2023) Dequantizing the quantum singular value
  transformation: Hardness and applications to quantum chemistry and the
  quantum {PCP} conjecture. SIAM Journal on Computing 52(4):1009--1038.
  \doi{10.1137/22M1513721}

\bibitem[{Gily{\'e}n et~al.(2019)Gily{\'e}n, Su, Low, and Wiebe}]{gilyen2019}
Gily{\'e}n A, Su Y, Low GH, et~al (2019) Quantum singular value transformation
  and beyond: exponential improvements for quantum matrix arithmetics. In:
  Proceedings of the 51st Annual ACM SIGACT Symposium on Theory of Computing
  (STOC 2019), pp 193--204, \doi{10.1145/3313276.3316366},
  \urlprefix\url{https://arxiv.org/abs/1806.01838v1}, full version:
  arXiv:1806.01838v1; numbering of cited results follows this version

\bibitem[{G{\"u}len et~al.(2023)G{\"u}len, M{\'e}moli, Wan, and
  Wang}]{gulen2023}
G{\"u}len AB, M{\'e}moli F, Wan Z, et~al (2023) A generalization of the
  persistent {Laplacian} to simplicial maps. In: 39th International Symposium
  on Computational Geometry (SoCG 2023), pp 37:1--37:17,
  \doi{10.4230/LIPIcs.SoCG.2023.37}, arXiv:2302.03771

\bibitem[{Gyurik et~al.(2022)Gyurik, Cade, and Dunjko}]{gyurik2022towards}
Gyurik C, Cade C, Dunjko V (2022) Towards quantum advantage via topological
  data analysis. Quantum 6:855. \doi{10.22331/q-2022-11-10-855}

\bibitem[{Gyurik et~al.(2026)Gyurik, Schmidhuber, King, Dunjko, and
  Hayakawa}]{gyurik2026}
Gyurik C, Schmidhuber A, King R, et~al (2026) Provable quantum speedups for
  computing persistence in topological data analysis. PRX Quantum 7:020361.
  \doi{10.1103/gvys-hl8h}, arXiv:2410.21258

\bibitem[{Haah(2019)}]{haah2019}
Haah J (2019) Product decomposition of periodic functions in quantum signal
  processing. Quantum 3:190. \doi{10.22331/q-2019-10-07-190}, arXiv:1806.10236

\bibitem[{Hansen and Ghrist(2019)}]{hansen2019}
Hansen J, Ghrist R (2019) Toward a spectral theory of cellular sheaves. Journal
  of Applied and Computational Topology 3:315--358.
  \doi{10.1007/s41468-019-00038-7}, arXiv:1808.01513

\bibitem[{Hatcher(2002)}]{hatcher2002}
Hatcher A (2002) Algebraic Topology. Cambridge University Press

\bibitem[{Hayakawa(2022)}]{hayakawa2022}
Hayakawa R (2022) Quantum algorithm for persistent {Betti} numbers and
  topological data analysis. Quantum 6:873. \doi{10.22331/q-2022-12-07-873},
  arXiv:2111.00433

\bibitem[{Hayakawa et~al.(2026)Hayakawa, Chen, and Hsieh}]{hayakawa2026walks}
Hayakawa R, Chen KC, Hsieh MH (2026) Quantum walks on simplicial complexes and
  harmonic homology: Application to topological data analysis with
  superpolynomial speedups. Quantum 10:2138. \doi{10.22331/q-2026-06-15-2138}

\bibitem[{Hayes et~al.(2025)Hayes, Wei, Feng, Merkurjev, and Wei}]{hayes2025}
Hayes N, Wei X, Feng H, et~al (2025) Persistent sheaf {Laplacian} analysis of
  protein flexibility. The Journal of Physical Chemistry B 129(17):4169--4178.
  \doi{10.1021/acs.jpcb.5c01287}, arXiv:2502.08772

\bibitem[{Hoeffding(1963)}]{hoeffding1963inequalities}
Hoeffding W (1963) Probability inequalities for sums of bounded random
  variables. Journal of the American Statistical Association 58(301):13--30.
  \doi{10.1080/01621459.1963.10500830}

\bibitem[{Huang et~al.(2018)Huang, Wang, Rohde, Luo, Zhao, Liu, Li, Liu, Lu,
  and Pan}]{huang2018demonstration}
Huang HL, Wang XL, Rohde PP, et~al (2018) Demonstration of topological data
  analysis on a quantum processor. Optica 5(2):193--198.
  \doi{10.1364/OPTICA.5.000193}

\bibitem[{{IonQ}(n.d.{\natexlab{a}})}]{ionqDebiasing}
{IonQ} (n.d.{\natexlab{a}}) Error mitigation - debiasing. {IonQ} Quantum Cloud
  Documentation,
  \urlprefix\url{https://docs.ionq.com/features/error-mitigation-debiasing},
  accessed 18 December 2026

\bibitem[{{IonQ}(n.d.{\natexlab{b}})}]{ionqNativeGates}
{IonQ} (n.d.{\natexlab{b}}) Native gates. {IonQ} Quantum Cloud Documentation,
  \urlprefix\url{https://docs.ionq.com/features/getting-started-with-native-gates},
  accessed 18 December 2026

\bibitem[{Javadi-Abhari et~al.(2024)Javadi-Abhari, Treinish, Krsulich, Wood,
  Lishman, Gacon, Martiel, Nation, Bishop, Cross, Johnson, and
  Gambetta}]{qiskit2024}
Javadi-Abhari A, Treinish M, Krsulich K, et~al (2024) Quantum computing with
  {Qiskit}. {\href{https://arxiv.org/abs/2405.08810}{{arXiv:2405.08810}}}

\bibitem[{Jones and Wei(2025)}]{jones2025petls}
Jones B, Wei GW (2025) {PETLS}: {PErsistent} topological {L}aplacian software.
  {\href{https://arxiv.org/abs/2508.11560}{{arXiv:2508.11560}}}

\bibitem[{King and Kohler(2026)}]{king2026}
King R, Kohler T (2026) Gapped clique homology on weighted graphs is
  {QMA}$_1$-hard and contained in {QMA}. SIAM Journal on Computing
  55(5):FOCS24‑137--FOCS24‑235. \doi{10.1137/24M1710243}, special Section
  FOCS 2024; arXiv:2311.17234

\bibitem[{Lieutier(2014)}]{lieutier2014harmonic}
Lieutier A (2014) Persistent harmonic forms. Talk slides, {GUDHI},
  \urlprefix\url{https://project.inria.fr/gudhi/files/2014/10/Persistent-Harmonic-Forms.pdf}

\bibitem[{Lin and Tong(2020)}]{lin2020filtering}
Lin L, Tong Y (2020) Optimal polynomial based quantum eigenstate filtering with
  application to solving quantum linear systems. Quantum 4:361.
  \doi{10.22331/q-2020-11-11-361}

\bibitem[{Lloyd et~al.(2016)Lloyd, Garnerone, and Zanardi}]{lloyd2016}
Lloyd S, Garnerone S, Zanardi P (2016) Quantum algorithms for topological and
  geometric analysis of data. Nature Communications 7:10138.
  \doi{10.1038/ncomms10138}, arXiv:1408.3106

\bibitem[{Lowe et~al.(2026)Lowe, Kim, Bondesan, and Hayakawa}]{lowe2026}
Lowe D, Kim MS, Bondesan R, et~al (2026) Complexity of normalized persistence
  problems for topological data analysis and local {Hamiltonians}.
  \doi{10.48550/arXiv.2607.03278}, arXiv:2607.03278,
  {\href{https://arxiv.org/abs/2607.03278}{{arXiv:2607.03278}}}

\bibitem[{McArdle et~al.(2026)McArdle, Gily{\'e}n, and Berta}]{mcardle2026}
McArdle S, Gily{\'e}n A, Berta M (2026) A streamlined quantum algorithm for
  topological data analysis with exponentially fewer qubits. Quantum 10:2058.
  \doi{10.22331/q-2026-04-10-2058}, arXiv:2209.12887

\bibitem[{M{\'e}moli et~al.(2022)M{\'e}moli, Wan, and Wang}]{memoli2022}
M{\'e}moli F, Wan Z, Wang Y (2022) Persistent {Laplacians}: properties,
  algorithms and implications. SIAM Journal on Mathematics of Data Science
  4:858--884. \doi{10.1137/21M1435471}, arXiv:2012.02808

\bibitem[{Nghiem(2025)}]{nghiem2025}
Nghiem NA (2025) New aspects of quantum topological data analysis: {Betti}
  number estimation, and testing and tracking of homology and cohomology
  classes. \doi{10.48550/arXiv.2506.01432}, arXiv:2506.01432,
  {\href{https://arxiv.org/abs/2506.01432}{{arXiv:2506.01432}}}

\bibitem[{Nghiem and Wei(2026)}]{nghiem2026hybrid}
Nghiem NA, Wei TC (2026) Hybrid quantum-classical framework for {Betti}-number
  estimation with applications to topological data analysis. Physical Review A
  114(4):042443. \doi{10.1103/nbn3-vggs}

\bibitem[{Nghiem et~al.(2025)Nghiem, Gu, and Wei}]{nghiem2025cohomology}
Nghiem NA, Gu XD, Wei TC (2025) Quantum algorithm for estimating {Betti}
  numbers using cohomology approach. Quantum 9:1955.
  \doi{10.22331/q-2025-12-23-1955}, arXiv:2309.10800

\bibitem[{Nghiem et~al.(2026)Nghiem, Babbush, Zalcman, Berry, Phan, Wei, and
  Hayakawa}]{nghiem2026mayer}
Nghiem NA, Babbush R, Zalcman A, et~al (2026) Quantum advantage in topological
  data analysis via {Mayer} homology.
  {\href{https://arxiv.org/abs/2609.28058}{{arXiv:2609.28058}}}

\bibitem[{Ren et~al.(2026)Ren, Wee, Chen, Qian, and Wei}]{ren2026}
Ren Y, Wee J, Chen X, et~al (2026) Persistent sheaf {Laplacian} analysis of
  protein stability and solubility changes upon mutation. Protein Science
  35(8):e70700. \doi{10.1002/pro.70700}, arXiv:2601.12219

\bibitem[{Russold(2022)}]{russold2022persistent}
Russold F (2022) Persistent sheaf cohomology. arXiv preprint
  {\href{https://arxiv.org/abs/2204.13446}{{arXiv:2204.13446}}}

\bibitem[{Scali et~al.(2024)Scali, Umeano, and Kyriienko}]{scali2024density}
Scali S, Umeano C, Kyriienko O (2024) Quantum topological data analysis via the
  estimation of the density of states. Physical Review A 110(4):042616.
  \doi{10.1103/PhysRevA.110.042616}

\bibitem[{Schmidhuber and Lloyd(2023)}]{schmidhuber2023}
Schmidhuber A, Lloyd S (2023) Complexity-theoretic limitations on quantum
  algorithms for topological data analysis. PRX Quantum 4:040349.
  \doi{10.1103/PRXQuantum.4.040349}, arXiv:2209.14286

\bibitem[{de~Silva et~al.(2011)de~Silva, Morozov, and
  Vejdemo-Johansson}]{desilva2011dualities}
de~Silva V, Morozov D, Vejdemo-Johansson M (2011) Dualities in persistent
  (co)homology. Inverse Problems 27(12):124003.
  \doi{10.1088/0266-5611/27/12/124003}

\bibitem[{Sorci(2025)}]{sorci2025classical}
Sorci J (2025) Analyzing and improving a classical {Betti} number estimation
  algorithm. {\href{https://arxiv.org/abs/2509.16171}{{arXiv:2509.16171}}}

\bibitem[{Wang et~al.(2020)Wang, Nguyen, and Wei}]{wang2020spectral}
Wang R, Nguyen DD, Wei GW (2020) Persistent spectral graph. International
  Journal for Numerical Methods in Biomedical Engineering 36(9):e3376.
  \doi{10.1002/cnm.3376}

\bibitem[{Wang and Wei(2026)}]{wang2026}
Wang XX, Wei GW (2026) Multi-dimensional persistent sheaf {Laplacians} for
  image analysis. Foundations of Data Science \doi{10.3934/fods.2026024},
  published online 27 August 2026

\bibitem[{Wei and Wei(2025)}]{wei2025}
Wei X, Wei GW (2025) Persistent sheaf {Laplacians}. Foundations of Data Science
  7:446--463. \doi{10.3934/fods.2024033}, arXiv:2112.10906

\bibitem[{Wolf et~al.(2025)Wolf, Fan, and Monod}]{wolf2025generalized}
Wolf A, Fan J, Monod A (2025) Generalized persistent {L}aplacians and their
  spectral properties.
  {\href{https://arxiv.org/abs/2509.20220}{{arXiv:2509.20220}}}

\bibitem[{Yegnesh(2016)}]{yegnesh2016persistence}
Yegnesh K (2016) Persistence and sheaves.
  {\href{https://arxiv.org/abs/1612.03522}{{arXiv:1612.03522}}}

\bibitem[{Yoder et~al.(2014)Yoder, Low, and Chuang}]{yoder2014fixed}
Yoder TJ, Low GH, Chuang IL (2014) Fixed-point quantum search with an optimal
  number of queries. Physical Review Letters 113(21):210501.
  \doi{10.1103/PhysRevLett.113.210501}

\bibitem[{Zomorodian and Carlsson(2005)}]{zomorodian2005computing}
Zomorodian A, Carlsson G (2005) Computing persistent homology. Discrete \&
  Computational Geometry 33(2):249--274. \doi{10.1007/s00454-004-1146-y}

\end{thebibliography}
\endgroup

\end{document}